\newif\ifjournal  

\ifjournal
  \documentclass[review,hidelinks,onefignum,onetabnum]{siamart251216}
\else
  \documentclass[times]{article}

  \usepackage{algorithm}
  \usepackage{geometry}
  \usepackage{natbib}
  \setcitestyle{numbers}

  \usepackage{amsthm}
    \theoremstyle{plain}
    \newtheorem{theorem}{Theorem}
    \newtheorem{corollary}{Corollary}
  \usepackage{url}

  \usepackage{orcidlink}
\fi

\usepackage{algpseudocode}
\usepackage{amsmath,amssymb}
\usepackage{cleveref}
\usepackage{booktabs}
\usepackage{graphicx}
\usepackage{multirow}
\usepackage[version=4]{mhchem}
\usepackage{booktabs}

\makeatletter

\newcommand{\setalgolineno}[1]{\setcounter{ALG@line}{\numexpr#1-1\relax}}
\makeatother

\begin{document}

\makeatletter
\def\blfootnote{\xdef\@thefnmark{}\@footnotetext}
\makeatother

\title{On the numerical stability and accuracy of the LOBPCG algorithm with reduced precision eigenvectors}

\ifjournal
\else
  \author{
    J.-L.~Fattebert\thanks{Oak Ridge National Laboratory}\enskip\orcidlink{0000-0002-1455-6160},
    A.~Prokopenko\footnotemark[1]\enskip\orcidlink{0000-0003-3616-5504}
  }
\fi

\maketitle

\begin{abstract}
We propose a mixed-precision implementation of the Locally Optimal Block Preconditioned Conjugate Gradient (LOBPCG) based on a reduced precision representation of the eigenfunctions at every step of the iterative solver, including the final solution.
It allows for a significant reduction in memory footprint of the solver, while also offering possible performance benefits.
We present numerical evidence of the algorithm stability and accuracy for some specific eigenvalue problems related to materials sciences and chemistry applications.
\end{abstract}

\blfootnote {%
This manuscript has been authored by UT-Battelle, LLC, under contract
DE-AC05-00OR22725 with the U.S. Department of Energy. The United States
Government retains and the publisher, by accepting the article for
publication, acknowledges that the United States Government retains a
nonexclusive, paid-up, irrevocable, world-wide license to publish or reproduce
the published form of this manuscript, or allow others to do so, for United
States Government purposes. The DOE will provide public access to these results
in accordance with the DOE Public Access Plan
(http://energy.gov/downloads/doe-public-access-plan).
}

\section{Introduction}

Driven in particular by modern computer hardware with enhanced numerical capabilities for low numerical precision (16-bits representation of floating point numbers or less), there is now high interest in exploring numerical algorithms at various precision.
While this trend is largely driven by Artificial Intelligence applications, it is of interest in general to the scientific community to evaluate the potential of using various precision levels for traditional scientific applications based on partial differential equation solvers
\cite{Abdelfattah2021,Higham_Mary_2022,Kashi2026}.
In traditional High-Performance Computing (HPC) applications, double precision (FP64) is the standard.
Most algorithms developed with that 64-bit representation of floating point numbers would not work at lower precision, that is if we simply replace all the floating point data types with lower precision (FP32 or lower) and leave everything else unchanged.
Therefore one is left with the task of finding new algorithms that are inherently more stable with lower precision numerical representations and evaluating the benefits of using lower precision where possible in many known algorithms.
Potential benefits of mixed-precision algorithms include a smaller memory footprint, faster time-to-solution, and a reduction in energy use. In this paper, we consider several common precisions shown in~\cref{tab:fp_numbers}.

\begin{table}[t]
  \caption{Floating point precisions and their characteristics: number of significand and
  exponent bits, smallest positive and largest normal numbers, machine epsilon
  $\epsilon$ and unit roundoff $u$.}
  \label{tab:fp_numbers}
  \centering
  \small
  \begin{tabular}{crrrrrr}
    \toprule
    Format   & Bits (s/e) & Min                         & Max                       & $\epsilon$                 & $u$ \\
    \midrule
    FP64     & 52/11      & $\approx2.2\times10^{-308}$ & $\approx1.8\times10^{308}$ & $\approx2.2\times10^{-16}$ & $\approx1.1\times10^{-16}$ \\
    FP32     & 23/8       & $\approx1.2\times10^{-38}$  & $\approx3.4\times10^{38}$  & $\approx1.2\times10^{-7}$  & $\approx6.0\times10^{-8}$ \\
    FP16     & 10/5       & $\approx6.1\times10^{-5}$   & $65504$                    & $\approx9.8\times10^{-4}$  & $\approx4.9\times10^{-4}$ \\
    BF16     &  7/8       & $\approx 1.2\times10^{-38}$ & $\approx3.4\times10^{38}$  & $\approx7.8\times10^{-3}$  & $\approx3.9\times10^{-3}$ \\
    \bottomrule
  \end{tabular}
\end{table}

There are various categories of mixed-precision algorithms or techniques.
These include emulation, that is simulating high-precision arithmetic operations with a set of lower precision operations.
These can be beneficial if the lower precision operations are much more efficient and their use can compensate for possibly using a larger number of operations.
Another technique is to use a lower precision internally, within a mathematical function, where high precision is unnecessary, while maintaining a high precision solution outside of that function.
A typical example is preconditioning where inexact solvers are used already, and lowering the precision of the preconditioner does not affect the overall solver \cite{Carson2018}.
Here we follow a third approach, and focus on reducing the precision for the numerical representation of the solution itself.
More specifically we focus on large scale eigenvalue problems with lower precision representation of the eigenvectors.
We propose in particular a mixed-precision implementation of Locally Optimal Block Preconditioned Conjugate Gradient (LOBPCG) algorithm to solve such problems iteratively.

LOBPCG is a powerful numerical linear algebra iterative algorithm for finding a small subset of the smallest (or largest) eigenvalues and the corresponding eigenvectors of a large symmetric, possibly generalized, eigenvalue problem.
It is a block algorithm in the sense that all the eigenpairs are iteratively updated concurrently.
This leads to the use of block linear algebra operations when manipulating the sets of trial eigenvectors relying on BLAS3 type operations, which can be very efficiently implemented on modern computer hardware.
It is a matrix-free algorithm based on a three-term recurrence compared to the two-term recurrence of a simple steepest descent algorithm, building $3m$-dimensional subspaces in the search for $m$ eigenpairs.
These subspaces contain at each iteration, in addition to the latest trial eigenvectors and the search directions associated to each of them, the difference between the latest trial eigenvectors and their approximation at the previous iterative step.
LOBPCG allows the use of a preconditioner which is typically crucial to substantially accelerate convergence and make it a competitive algorithm.

The original LOBPCG algorithm publication in 2001 by Knyazev \cite{lobpcg} was followed by a couple of other publications by Knyazev and collaborators providing implementation details \cite{Knyazev2005,Knyazev2007}.
An important aspect of its implementation is the ``soft-locking'' of already converged eigenvectors.
This is different from deflation: with ``soft-locking'', converged eigenpairs remain part of the subspace used to approximate the eigenpairs, but gradients or search directions associated with those and differences between those and their previous approximations are not computed anymore.
This leads to solving a Rayleigh-Ritz problem of dimension $3m-2m_c$ instead of $3m$ when $m_c$ eigenpairs are converged.
Some modifications to the original LOBPCG algorithm were proposed later on to enhance its numerical stability \cite{HETMANIUK2006,Duersch2018}.
LOBPCG has been successfully used in various applications, including for electronic structure calculations \cite{BOTTIN2008,nottoli2023} and nuclear structure computation \cite{MARIS2022}.
Related to this paper, a mixed-precision LOBPCG was recently proposed by Kressner, Ma and Shao~\cite{kressner2023}.
Their focus was mainly on using a lower precision preconditioner combined with a mixed-precision Cholesky-QR orthogonalization procedure.
They also follow the natural idea of using lower precision in the initial iterations before switching to the working precision when getting close to the solution.
A comparison between their work and our contribution in this paper is presented in \cref{tab:compare}.

\begin{table}[t]
    \caption{Options explored in this paper compared to Ref.~\cite{kressner2023}.}
    \label{tab:compare}
    \centering
    \begin{tabular}{ccc}
      \toprule
        Feature & Kressner--Ma--Shao \cite{kressner2023} & This paper \\ 
        \midrule
        Eigenvector storage & FP64 & FP64/FP32 \\
        precision && \\[4pt]
        Rayleigh-Ritz precision & FP64 & FP64 \\[4pt] 
        Preconditioner type & sparse Cholesky & geometric multigrid \\
        & factorization & \\[4pt] 
        Preconditioner cost & high & low \\[4pt] 
        Preconditioner  & FP32 & FP64/FP32/BF16 \\
        precision && \\[4pt] 
        Orthogonalization & two-steps mixed-precision & single-step mixed-precision \\
        & Cholesky-QR & Cholesky-QR \\[4pt] 
        Applications used & SuiteSparse Matrix & Finite-difference Laplacian \\
        for demonstration & Collection (5 matrices) & and DFT Hamiltonians \\
      \bottomrule
    \end{tabular}
\end{table}


We should also mention here several other research efforts in mixed-precision algorithms very relevant to the work presented here, although not specific to eigensolvers.
Aliaga et al.~\cite{aliaga2022} proposed a mixed-precision GMRES with Krylov vectors stored in lower precision.
In \cite{Yamazaki2015}, Yamazaki et al. proposed a mixed-precision Cholesky-QR that we will not only use within LOBPCG, but for which the mixed-precision analysis is very relevant to LOBPCG.
In \cite{carson2026}, Carson et al. proposed a mixed-precision approach for SVD using Gram matrix in higher precision than the singular vectors.

In this paper, we present a fully mixed-precision LOBPCG approach.
Our main focus is in working with lower precision eigenvectors all the way to the end of the iterative process.
We describe the LOBPCG algorithm and its variants and adaptation for mixed-precision in \Cref{se:method}, followed by some implementation details in \Cref{se:implementation}.
Numerical experiments demonstrating stability, accuracy and convergence rates are presented in \Cref{se:results}

\section{Numerical Algorithm}
\label{se:method}

\subsection{The LOBPCG algorithm}

As a baseline, we follow the algorithmic details as proposed by Knyazev et al. in \cite{Knyazev2005,Knyazev2007}.
Our equivalent version of it is shown in \Cref{alg:lobpcg}.
Starting from an initial guess for the $m$ eigenvectors given by a ``tall-and-skinny'' matrix $X\in\mathbb{R}^{n\times m}$ with $m\ll n$, the algorithm iteratively computes the lowest $m$ eigenvalues of a large sparse $n\times n$ symmetric matrix $A$.
Here we focus on real symmetric matrices $A$ and the eigenvalue problem
\begin{equation}
    AX=X \Lambda,
\end{equation}
where $\Lambda$ is a diagonal $m\times m$ matrix composed of the lowest eigenvalues $\lambda_i, i=1,\dots,m$ of $A$.
We will also refer to ``tall-and-skinny'' matrices such as $X$ as \emph{multivectors}.

In LOBPCG, a trial solution $X$ is updated by finding the optimal linear combination of vectors in the space spanned by the current approximation, the approximation at the previous step, and preconditioned gradient direction based on the current residual of the eigenvalue problem.
It can be written as
\begin{equation}
    X_{k+1} = X_k Y_X + W_k Y_W + P_k Y_P,
\end{equation}
where $P_k$ is the difference between $X_k$ and $X_{k-1}Y_X$ for the $Y$ computed at the previous step,
and
\begin{equation}
    W=T(AX_k-X_k\Lambda_k).
\end{equation}
Here, $T$ is a preconditioner and $\Lambda_k$ a diagonal matrix made of the Rayleigh quotients values $\widetilde\lambda_i=\frac{x_i^T Ax_i}{x_i^T x_i}$, with
$x_i$ denoting column $i$ of $X$.
The matrices $Y_X$, $Y_W$ and $Y_P$ are $m\times m$ matrices determined by solving for the $m$ lowest eigenvalues of the Rayleigh-Ritz problem
\begin{equation}\label{eq:rr}
    S^TAS Y=S^TS Y\Lambda,
\end{equation}
where $S=\left[X_k,W,P\right]$, and
\begin{equation}
    Y = \begin{bmatrix}
Y_X  \\
Y_W \\
Y_P
\end{bmatrix}.
\end{equation}
Note that in algorithm \ref{alg:lobpcg}, $P$ is implicitly updated as
\begin{equation}
    P \leftarrow W Y_W+P Y_P
\end{equation}
and
\begin{equation}
    X \leftarrow XY_X+P
\end{equation}
(see \Cref{alg:lobpcg} line \ref{line:xp}) and no reference to $X_{k-1}$ is ever made.

An important aspect of the LOBPCG algorithm is the so-called \emph{soft-locking} introduced in \cite{Knyazev2005} and described in more details in \cite{Knyazev2007}.
This refers to the removal of columns of $W$ and $P$ from the iterative process when the eigenpairs associated with those columns have converged
(see algorithm \ref{alg:lobpcg}, line \ref{line:soft_locking}).
This is different from the deflation procedure used in various other solvers, as in soft-locking all the columns of $X$ participate in Rayleigh-Ritz procedure until full convergence.
With soft-locking, the number of active columns in $W$ and $P$ is $|I| \le m$, where $I$ is the set of indexes associated with eigenvalues not converged yet and $|I|$ denotes the cardinality of the set $I$.
This set $I$ is defined by the set of eigenpairs associated with a residual norm larger than a tolerance $\tau$.
As will be shown below, a tolerance adapted to the level of precision chosen for the eigenvectors will be needed in our mixed precision approach.

An important implementation detail is how to handle matrices with inactive columns.
In our implementation, ``soft-locking'' is implemented by reordering the column vectors of the multivectors as needed at the end of each iteration so that the indexes associated with the converged eigenpairs are contiguous and start at zero.
This leads to better numerical efficiency in the subsequent BLAS3 linear algebra operations, while allowing out-of-order locking.
In our implementation, we allow a soft-locked vector to become active again.
To avoid repeated permutations of the same vectors in multiple consecutive iterations, permutations are tracked and applied consistently to the Ritz vectors coming out of the Rayleigh-Ritz procedure, since those are ordered in ascending eigenvalues order.
This is particularly needed when eigenvalues others than the lowest ones converge first, as observed in some of our numerical tests.


Note that ``soft-locking'' is important not only from an efficiency point of view.
While it reduces the computational work in later iterations, it is also used to avoid numerical issues in finite precision.
Indeed, as $X_k$ converges towards the solution, the columns of $P$ which implicitly track the changes in $X$ from one iteration to the next can become very small in magnitude.
In addition, the columns of $W$ also become very small as the residuals of the eigenvalue problem converge towards zero.
As a result, the matrix $M=S^TS$ in Eq. (\ref{eq:rr}) becomes ill-conditioned.

Hetmaniuk and Lehoucq \cite{HETMANIUK2006} proposed to reduce numerical issues related to that ill-conditioning by enforcing the orthonormality of $S$, which is done by additional operations to orthogonalize $P$ with respect to $X$ after the Rayleigh-Ritz step, and orthogonalize $W$ with respect to $X$ and $P$ before the next Rayleigh-Ritz step.

\begin{algorithm}[ht]
\caption{LOBPCG algorithm}
\label{alg:lobpcg}
\begin{algorithmic}[1]
\algtext*{EndIf} 
\Require Block size $m$, initial $X\in\mathbb{R}^{n\times m}$ (linearly independent),
        operator $A(\cdot)$, preconditioner $T(\cdot)$,
        tolerance \texttt{tol}, \texttt{max\_iterations}
\Ensure Approximate eigenpairs $(X,\Lambda)$ for $AX = X\Lambda$ (smallest $m$)

\State Allocate multivectors $W,P,AX,AW,AP \in \mathbb{R}^{n\times m}$

\State $R \gets \mathrm{chol}(X^{T}X)$, $X \gets X R^{-1}$ 
\Comment{orthonormalize $X$}

\State $I \gets \{1,2,\dots,m\}$

\For{$k = 0,1,\dots,\texttt{max\_iterations}$}
    \If{$k=0$}
        \State $AX \gets A(X)$
    \Else
        \State $W_{I} \gets T(W_{I})$ \Comment{precondition residuals}
        \State $R \gets \mathrm{chol}(W_{I}^{T}W_{I})$, $W_{I} \gets W_{I}R^{-1}$
        \Comment{orthonormalize $W_I$}
        \State $AW_{I} \gets A(W_{I})$
        \If{$k>1$}
            \State $R \gets \mathrm{chol}(P_{I}^{T}P_{I})$, $P_{I} \gets P_{I}R^{-1}$ 
            \Comment{orthonormalize $P_I$}
            \State $AP_{I} \gets AP_{I}R^{-1}$ \Comment{update $AP_I$ consistently}
        \EndIf
    \EndIf  

    \If{$k>1$} \Comment{Build $(m+2|I|) \times (m+2|I|)$ matrices }
        \State
        $\mathrm{K} \gets
        \begin{bmatrix}
        \Lambda & X^{T}AW_{I} & X^{T}AP_{I}\\
        W_{I}^{T}AX & W_{I}^{T}AW_{I} & W_{I}^{T}AP_{I}\\
        P_{I}^{T}AX & P_{I}^{T}AW_{I} & P_{I}^{T}AP_{I}
        \end{bmatrix}$
        \State
        $\mathrm{M} \gets
        \begin{bmatrix}
        I & X^{T}W_{I} & X^{T}P_{I}\\
        (X^{T}W_{I})^{T} & I & W_{I}^{T}P_{I}\\
        (X^{T}P_{I})^{T} & (W_{I}^{T}P_{I})^{T} & I\label{line:M3}
        \end{bmatrix}$ \label{line:gram}
        
    \ElsIf{$k>0$} \Comment{build $(m+|I|) \times (m+|I|)$ matrices}
        \State
        $\mathrm{K} \gets
        \begin{bmatrix}
        \Lambda & X^{T}AW_{I}\\
        W_{I}^{T}AX & W_{I}^{T}AW_{I}
        \end{bmatrix}$,
        $\mathrm{M} \gets
        \begin{bmatrix}
        I & X^{T}W_{I}\\
        (X^{T}W_{I})^{T} & I \label{line:M2}
        \end{bmatrix}$
    \Else \Comment{build $m\times m$ matrices}
        \State
        $\mathrm{K} \gets
        \begin{bmatrix}
        X^{T}AX
        \end{bmatrix}$,
        $\mathrm{M} \gets
        \begin{bmatrix}
        I
        \end{bmatrix}$
\EndIf

    \State Solve Rayleigh-Ritz problem $\mathrm{K}\,Y = \mathrm{M}\,Y\,\Lambda$
    \State Keep $m$ smallest eigenvalues in diagonal $\Lambda$ and corresponding columns of $Y$

    \If{$k>1$}
        \State Partition $Y$ into three blocks 
        $Y = \begin{bmatrix}Y_x\\ Y_w\\ Y_p\end{bmatrix}$ associated with $X, W_I, P_I$ 
        \State $P  \gets W_IY_w + P_IY_p$, $AP \gets AW_IY_w + AP_IY_p$
        \State $X  \gets XY_x + P$, $AX \gets AXY_x + AP$ \label{line:xp}
    \ElsIf{$k>0$}
        \State Partition $Y$ into two blocks
        $Y = \begin{bmatrix}Y_x\\ Y_w\end{bmatrix}$ associated with $X, W_I$ 
        \State $P  \gets W_IY_w$, $AP \gets AW_IY_w$
        \State $X  \gets XY_x + P$, $AX \gets AXY_x + AP$
    \Else
        \State $X  \gets XY$, $AX \gets AXY$
    \EndIf

    \State $W \gets AX - X\Lambda$ \Comment{evaluate residuals}
    \State\label{line:I} Set $I=\{j\in\{1,\dots,m\} \mid \lVert W_j\rVert > \texttt{tol}\}$
 \label{line:soft_locking} 
    \Comment update active set $I$
    \State \textbf{if} $I=\emptyset$
        \textbf{break}
\EndFor

\end{algorithmic}
\end{algorithm}
\subsection{Mixed-precision}

When it comes to introducing mixed-precision into an algorithm implementation such as LOBPCG, the number of precision knobs can be quite large.
In principle, the storage precision of each data array, as well as the precision of each operation could be specified independently.
Multi-precision representation of a single data array could even be considered.
In practice, it is appropriate to limit the number of options to a reasonable set determined on our understanding of the algorithm.
In our LOBPCG implementation, we chose a set of options as listed in \cref{tab:precision_options}.
The first choice is the precision used to represent the multivectors in LOBPCG.
We choose to use one precision level for all multivectors in LOBPCG, outside of the internal operations of the preconditioner.
The second precision is chosen to store the sparse matrix $A$ acting on a multivector has to be specified.
When $A$ is applied to a multivector $V$, we carry out the operation at the precision corresponding to the highest of either $A$ or $V$, before storing the result into a multivector at the same precision of all the multivectors.
As a third option we introduce what we call ``internal'' precision, that is the precision in which we represent all the Gram matrices resulting from the product of a multivector transposed by another (or the same) multivector.
This is also the precision used to accumulate the results of these products into Gram matrices.
In addition, we also used that precision level for all the operations done on these Gram matrices, such as a Cholesky decomposition in Cholesky-QR or the diagonalization of a dense matrix eigenvalue problem $AX=BX\Lambda$.
Finally, we introduce a fourth precision option which is the precision of the preconditioner $T$.
This specifies the level of precision of all the data arrays and operations done within the preconditioner.

\begin{table}[t]
    \caption{Precision options considered in our LOBPCG implementation.
    ``Internal'' refers to operations and storage of $m\times m$ dense matrices, in particular in Cholesky-QR and Rayleigh-Ritz.
    }
    \label{tab:precision_options}
    \centering
    \begin{tabular}{lccl}
    \toprule
      \multirow{2}{*}{Options} & \multirow{2}{*}{Precisions} & \multirow{2}{*}{Description} \\
      & & \\
    \midrule
         Multi-vectors & FP64, FP32 & $n\times m$ multivectors 
         \\
         Operator & FP64 & matrix-free $A(\cdot)$  \\
         Internal & FP64 & $m\times m$ matrices
         \\
         Preconditioner & FP64, FP32, BF16 & matrix-free $T(\cdot)$ \\
    \bottomrule
    \end{tabular}
\end{table}

Before describing our mixed-precision approach, let us discuss the possibility of using FP32 for all data and operations in Algorithm \ref{alg:lobpcg}.
If one attempts to run with that simple option, the algorithm generally fails after a few iterations, when the Gram matrix $M$ (Algorithm \ref{alg:lobpcg}, line \ref{line:M3} and \ref{line:M2}) is not positive definite anymore and the RR problem becomes ill-defined.
While this matrix is expected to always be positive definite in exact arithmetic, the non-positiveness comes from the fact that the condition number of the matrix $[X,W,P]$ is high, leading to inaccurate evaluation of the Gram matrix elements.
One option is to use the version of LOBPCG proposed in ~\cite{HETMANIUK2006}, which prevents this issue by building an orthogonal basis for $[X,W,P]$, at the cost of some extra orthogonalization.
In FP32 however, orthogonalization can be numerically inaccurate, leading to blocks in $M$ which differ significantly from the identity matrix for orthogonalized vectors, including those shown in line \ref{line:gram} of \Cref{alg:lobpcg}.
Therefore, those blocks need to be recomputed explicitly instead of being assumed to be identity blocks.
This idea was mentioned in \cite{Knyazev2007}, but not necessary for full double precision computations.
This becomes an algorithm where orthogonalization is not expected to be perfect, but rather keeping the columns of the multivectors from becoming almost linearly dependent.
Rather than introducing the extra orthogonalization steps proposed in \cite{HETMANIUK2006}, one can also enhance the accuracy of the Gram matrix $M$ by computing its coefficients in FP64 precision, that is by accumulating the partial sums in the dots products of two columns vectors in FP64.
This is often enough to ensure the positive definiteness of $M$, albeit not preventing the possible numerical instabilities related to ill-conditioned multivectors.

Motivated by the observations above, our mixed-precision approach is based on the following key ingredients and following modifications to Algorithm \ref{alg:lobpcg}:
\begin{itemize}
    \item Use a lower than FP64 precision to represent all the multivectors
    \item Use a higher precision for the RR matrices storage and their matrix elements computations/accumulation,     
    \item Recompute all the RR blocks at every step instead of assuming exact orthogonality, see Algorithm \ref{algo:mod} 
    \item Use appropriate and not excessively tight tolerances on residual norms in soft-locking, line \ref{line:I}.
\end{itemize}

Note that recomputing RR blocks is similar to the orthogonalization-free Rayleigh-Ritz proposed by Xu et al. \cite{Xu2026}.
While it requires some extra costly operations to build explicitly these diagonal blocks, these represent less than a quarter of all the matrix elements to be computed to prepare for the RR process in LOBPCG.
In addition, building an $m\times m$ block is cheaper that an extra orthogonalization step which would also require rebuilding an $n$-column multivector in addition to the Gram matrix evaluation.
We also noticed that computing explicitly these diagonal blocks often helps even in full double precision LOBPCG, therefore we will use that option for all the numerical experiments presented in this paper.

The approach we propose is motivated by the fact that the main computational cost and memory load are associated with multivectors.
Reducing the precision of the main data structures (multivectors) directly reduces the memory footprint of the entire solver by construction.
Indeed, LOBPCG relies on numerous multivectors in addition to the trial eigenvectors, including the search directions $W$ and the difference between trial eigenvectors at consecutive steps $P$, all of which are represented with the same precision in our algorithm.
Each multivector stores $m\times n$ floating point values, which requires orders of magnitude more memory than the $m\times m$ Rayleigh-Ritz blocks and Cholesky matrices for the typical use case where $n\gg m$.
Unlike algorithms that use lower precision only in the early iterations before switching to full precision in the later iterations, we show below that LOBPCG can work with FP32 vectors all the way through.

\begin{algorithm}
\caption{LOBPCG extra blocks evaluations (adaptation of Algorithm \ref{alg:lobpcg})}\label{algo:mod}
\begin{algorithmic}[1]
\setalgolineno{15} 
        \State
        $\mathrm{K} \gets
        \begin{bmatrix}
        X^{T}AX & X^{T}AW_{I} & X^{T}AP_{I}\\
        W_{I}^{T}AX & W_{I}^{T}AW_{I} & W_{I}^{T}AP_{I}\\
        P_{I}^{T}AX & P_{I}^{T}AW_{I} & P_{I}^{T}AP_{I}
        \end{bmatrix}$
        \State
        $\mathrm{M} \gets
        \begin{bmatrix}
        X^{T}X & X^{T}W_{I} & X^{T}P_{I}\\
        (X^{T}W_{I})^{T} & W_I^{T}W_I & W_{I}^{T}P_{I}\\
        (X^{T}P_{I})^{T} & (W_{I}^{T}P_{I})^{T} & P_I^{T}P_I
        \end{bmatrix}$
\setalgolineno{18}
        \State
        $\mathrm{K} \gets
        \begin{bmatrix}
        X^{T}AX & X^{T}AW_{I}\\
        W_{I}^{T}AX & W_{I}^{T}AW_{I}
        \end{bmatrix}$,
        $\mathrm{M} \gets
        \begin{bmatrix}
        X^{T}X & X^{T}W_{I}\\
        (X^{T}W_{I})^{T} & W_I^{T}W_I
        \end{bmatrix}$
\end{algorithmic}
\end{algorithm}


There are various ways of stabilizing LOBPCG in general that were introduced in the double precision context.
Hetmaniuk and Lehoucq (HL) \cite{HETMANIUK2006} proposed to work in an orthogonal basis, by making $X$, $P$ and $W$ all orthonormal and orthogonal to each other.
In the mixed-precision context, Kressner et al. \cite{kressner2023} orthogonalize $W$ with respect to $X$ and $P$, which is a partial HL stabilization.

In this paper, we will consider a modified version of the original LOBPCG algorithm with explicit evaluation of $AX=A(X)$ and $AP=A(P)$, applying the matrix-free operator $A(\cdot)$ instead of the recurrence matrix products expressions (see Algorithm \ref{algo:modA}).
We should point at the fact that Algorithm modification \ref{algo:modA} can sometimes be beneficial even in double precision computations.
Indeed, it replaces large matrix multiplications ($2\times m^2 n$ operations) by sparse matrix multivectors multiplications ($O(nm)$ operations) assuming the number of non-zero elements/row in $A$ is bounded independently of the matrix size.
While the former may be involving more efficient arithmetic operations, the latter may require substantially fewer operations for large problems. 

\begin{algorithm}
\caption{Apply A() explicitly to $X$ and $P$
(adaptation of Algorithm \ref{alg:lobpcg})}
\label{algo:modA}
\begin{algorithmic}[1]
    \setalgolineno{13} 
    \State $AP_I\gets A(P_I)$ 
    \setalgolineno{25}
    \State $P\gets W_IY_w + P_IY_p$ (no $AP$ update needed)
    \State $X\gets XY_x + P$, $AX \gets A(X)$
    \setalgolineno{29} 
    \State $P\gets W_I Y_w$ (no $AP$ update needed)
    \State $X\gets XY_x + P$, $AX \gets A(X)$
    \setalgolineno{32} 
    \State $X\gets XY$, $AX \gets A(X)$
    \end{algorithmic}
\end{algorithm}

\subsection{Connections with mixed-precision Cholesky-QR}

An important related algorithm is the Cholesky-QR orthogonalization.
Not only is it often the orthogonalization of choice in LOBPCG, it involves a similar mix of multivector operations and dense linear algebra operations on $m\times m$ matrices.
While LOBPCG works with multivectors for trial eigenvectors and RR in the space spanned by these multivectors, Cholesky-QR orthogonalizes the columns of a multivector using Cholesky factorization for the Gram matrix in the space spanned by these multivectors.
As a result, our mixed-precision LOBPCG is also closely related to mixed-precision approaches proposed for Cholesky-QR, specifically the one proposed by Yamazaki et al. \cite{Yamazaki2015,Yamazaki2015b}.
To orthonormalize the columns of a multivector $V$, Yamazaki et al. proposed an algorithm composed of the following three main steps \cite{Yamazaki2015}:
\begin{align*}
\textbf{1.} \quad &\text{Compute Gram matrix } M := V^T V \\
&\text{with an error }E_1 = M - \widehat{M}
\text{ such that } \|E_1\| \le c_1 \epsilon_1 \|V\|^2. \\[0.5em]
\textbf{2.} \quad &\text{Cholesky factorization } R^T R := M \\
&\text{with an error } E_2 = R^T R - \widehat{M}
\text{ such that } \|E_2\| \le c_2 \epsilon_2 \|\widehat{M}\|. \\[0.5em]
\textbf{3.} \quad &\text{Forward-substitution } Q := V R^{-1} \\
&\text{with an error }E_3=\widehat{Q} - Q
\text{ such that } \|E_3\| \le c_3 \epsilon_3 \|V\|\,\|R^{-1}\|.
\end{align*}
The scalar values $\epsilon_i, i=1,2,3$ are the machine epsilon associated with the precision used for the arithmetic operations at each step.
Yamazaki et al. showed that the error on the orthonormalized matrix $Q$ depend on the accuracy used at each step according to
$$\|I-\hat Q^T\hat Q\|_2 
\leq
O(\epsilon_{1,2}\kappa(V)^2
+\epsilon_3\|\hat Q\|_2 \kappa(V)
+(\epsilon_{3}\kappa(V))^2)$$
where $\kappa(V)$ is the condition number of $V$ and $\epsilon_{1,2} = \max\{\epsilon_1,\epsilon_2\}$.
In particular, and of utmost importance for our use case,
\begin{equation}\label{eq:error_q}
    \|I-\hat Q^T \hat Q\| \leq O(\epsilon_d\kappa(V))
\end{equation}
when $\epsilon_1=\epsilon_2=\epsilon_d^2$ and $\epsilon_3=\epsilon_d$.
This is better than uniform precision block orthogonalization methods which typically have an error $O(\epsilon_d\kappa(V)^2)$ \cite{Yamazaki2015}.
In this paper we will use FP64 for steps 1 and 2 to accumulate the computation of the elements of $M$ and factorize $M$, and lower precision $\epsilon_d$ for the multivector $V$ and thus step 3.
We will do that not only for the orthonormalization steps in LOBPCG, but also for the Rayleigh-Ritz procedure, carrying out the matrix elements computations and diagonalization in FP64.
As mentioned earlier, not doing that for $V$ represented in FP32 for example leads to an early failure of LOBPCG, with a non-positive-definite matrix $M$.

In the context of this paper, the results from \cite{Yamazaki2015} show that using a higher precision at steps 1 and 2 reduces the potential pitfalls related to the conditioning of the original multivector $V$.
In step 3, with eigenfunctions in lower precision, $\epsilon_3$ is the lower precision one which leads to an error dominated by the first order term $\epsilon_{low}\|\hat Q\|_2 \kappa(V)$.



\subsection{Some theoretical results}

In finite precision computations, we often refer to machine precision, or machine epsilon $(\epsilon _{mach})$, which is the difference between $1.0$ and the next larger representable floating-point number.
Unit round-off $u$ is the upper bound on the relative error due to rounding a real number to its nearest floating-point representation.
In standard round-to-nearest systems, it is defined as half of the machine epsilon $u = \epsilon_{mach} / 2$.
Below we use the standard model of floating-point arithmetic (see \cite{higham2002accuracy}, section 2.2).
That is the result of a finite precision arithmetic operations between two numbers $a$ and $b$ is given by
$$
fl(a\; op\; b) = (a \;op\; b)(1 + \delta)\; \text{ with } \delta < u \text{ and } op \in \{+,-,\times,/\}
$$
where u is the unit round-off at a given precision.

The first theorem below is about the residual error one would obtain from rounding an exact eigenvector in finite precision, rather than about the convergence or stability of LOBPCG.

\begin{theorem}
\label{th:th1}
Let us assume we can represent exactly a symmetric $n\times n$ matrix $A$ and its eigenvalues $\lambda_j, j=1,\dots,n$.
Let also assume we are working in finite precision arithmetic with precision $u_w$ satisfying $n \ll u^{-2}_w$.
The residual of the eigenvalue problem $Av=\lambda v$ for an exact normalized eigenvector $\|v_j\|=1$ represented in finite precision with $u\geq u_w$ satisfies with a very high probability
    \begin{equation}
        \|r_j\|_2 \leq s(A)u + O(u^2)
    \end{equation}
    where $s(A):=max_{i,j=1,\dots,n}{|\lambda_i-\lambda_j|}$, the spread of matrix $A$.
\end{theorem}

\begin{proof}
The component $i$ of the residual vector $r_j$ associated with the eigenvalue $\lambda_j$ is given by
\begin{eqnarray}\label{eq:rij}
    r_{j,i} &=& \sum_{k=1}^n \left(A_{ik} -\lambda_j\delta_{ik}\right)fl(v_{j,k}) 
    = \sum_{k=1}^n \left(A_{ik}-\lambda_j\delta_{ik}\right)v_{j,k}(1+\delta_k) 
    \nonumber \\
    &=& \sum_{k=1}^n \left(A_{ik}-\lambda_j\delta_{ik}\right)v_{j,k}\delta_k
\end{eqnarray}
with $|\delta_k|<u$.
Here $\delta_{ik}$ (with two indices) is the Kronecker delta, and we have used the fact that $v_j$ is an exact eigenvector of $A$ associated with the exact eigenvalue $\lambda_j$, and thus $(A-\lambda_j)v_j=0$.
To evaluate the accumulation error in the sum needed to compute $\|r_j\|^2$, we follow Higham and Mary probabilistic error analysis~\cite{Higham2019}.
We assume the error introduced in (\ref{eq:rij}), in addition to $\delta_k$ when converting to precision $u_w$, are independent random variables of mean zero and bounded in absolute value by $u_w$.
As in \cite{Higham2019}, we define
\begin{equation}
    \widetilde\gamma_n(\lambda)=
    exp\left(\lambda\sqrt{n}u_w+
\frac{nu_w^2}{1-u_w}
\right)-1
\end{equation}
which satisfies the inequality
\begin{equation}
    \widetilde\gamma_n(\lambda) \leq \lambda\sqrt{n}u_w + O(u_w^2)
\end{equation}
It follows that the forward error bound for the dot product $d=x^T y$ satisfies
\begin{eqnarray}
    \frac{|d-\hat d|}{d} 
    \leq 
    \widetilde\gamma_n(\lambda) \frac{|x|^T |y|}{|x^T y|}
\end{eqnarray}
where $|x|$ denotes the vector of absolute values, ($|x_i|$).
This error bound is only correct with a high probability for $\lambda\sim 6$ (see \cite{Higham2019}).
We thus have
\begin{equation}
    \|r_j\|_2^2 
    \leq s(A)^2 u^2 [1+|v^T|\cdot|v|(\lambda\sqrt{n}u_w + O(u^2_w))],
\end{equation}
and therefore
\begin{equation}
    \|r_j\|_2 
    \leq s(A) u [1+\frac{1}{2}|v^T|\cdot|v|(\lambda\sqrt{n}u_w + O(u^2_w))].
\end{equation}
\end{proof}

Theorem \ref{th:th1} above assumes that the symmetric matrix (A) and its eigenvalues can be represented exactly.
This is rarely true in the real applications.
While Finite-difference coefficients may be exactly representable in some cases, DFT potentials generally are not.
In practice, we can however apply this theorem with an operator $A$ and its eigenvalues at higher precision than $v_j$.
Indeed, we have:

\begin{corollary}
\label{th:co1}
Let us assume we have a symmetric matrix $A$ and its eigenvalues $\lambda_j, j=1,\dots,N$ represented at precision $u_{high}$, the same precision used for arithmetic operations.
The residual of the eigenvalue problem $Av=\lambda v$ for a normalized eigenvector $v_j$ represented in precision $u_{low}$, with $u_{low}\gg u_{high}$, satisfies with a very high probability
\begin{equation}
\label{eq:cor}
    \|r_j\|_2 \leq s(A) u_{low} +O(u_{low}^2).
\end{equation}
\end{corollary}

\begin{proof}
The component $i$ of the residual vector $r_j$ associated with the eigenvalue $\lambda_j$ is given by
\begin{eqnarray}
    r_{j,i} 
    &=& \sum_{k=1}^n fl_{high}\left(A_{ik} -\lambda_j\delta_{ik}\right)fl_{low}(v_{j,k}) 
    \nonumber \\
    &=& \sum_{k=1}^n \left(A_{ik} -\lambda_j\delta_{ik}\right)(1+\delta_{high,k})
     v_{j,k}(1+\delta_{low,k}) 
     \nonumber \\
    &=& \sum_{k=1}^n \left(A_{ik} -\lambda_j\delta_{ik}\right)
     v_{j,k}(\delta_{high,k}+\delta_{low,k}+\delta_{high,k}\delta_{low,k})
     \nonumber
\end{eqnarray}
with $|\delta_{high,k}|<u_{high}$ and $|\delta_{low,k}|<u_{low}$.
Neglecting the terms in $\delta_{high,k}$ and $\delta_{high,k}\delta_{low,k}$, we end up with the same equation as (\ref{eq:rij}) with $\delta_{low,k}$ instead of $\delta_k$, and thus the result.
\end{proof}


Next we examine the relationships between residual norm $\|R\|_2$ and the approximation error made on the eigenvalues due to finite precision.
To do that we introduce $\delta_m=\lambda_{m+1} - \widetilde{\lambda}_m > 0$ to denote the gap between the largest computed eigenvalue and the rest of the spectrum of $A$, $\{\lambda_k\}_{k=m+1}^n$.
Based on the work of Mathias \cite{Mathias1998} and Ovtchinnikov \cite{ovtchinnikov2006ii}, we have the following error estimate
\begin{equation}\label{eq:residual_error}
    \max_{i=1,\dots,m}|\widetilde\lambda_i-\lambda_i| \leq \|R\|_2^2/\delta_m
\end{equation}
where $\tilde\lambda_i$ is the finite precision approximation to the eigenvalue $\lambda_i$.

Given a LOBPCG residual threshold $\tau$ chosen as convergence criterion, we have
\begin{equation}
    \|R\|_2 \leq \|R\|_F \leq \sqrt{m} \tau
\end{equation}
which leads to an a priori error estimate
\begin{equation}\label{eq:estimate}
    \max_{i=1,\dots,m}|\widetilde\lambda_i-\lambda_i| \leq m\tau^2/\delta_m.
\end{equation}

One should be careful when using these estimates in practice since they assume an exact arithmetic.
While we are interested in the error on the eigenvalues coming from the finite precision used to represent the eigenvectors, the expressions above usually involve additional inexact arithmetic operations when evaluating $\|R\|_2$ and $\widetilde\lambda_i,i=1,\dots,m$ in finite precision.
A key insight from these estimates however is the quadratic dependence of the eigenvalue errors on residual norm, promising the possibility of achieving a good accuracy on the eigenvalues with residuals that do not need to be very tightly converged.

\subsection{Multigrid Preconditioner}

For the numerical examples shown in this paper, we use a matrix-free preconditioner as previously proposed for DFT problems discretized by finite differences \cite{Fattebert2001, FATTEBERT2003}.
We can write this preconditioner as 
\begin{equation}
    T=\widetilde L^{-1}(I-\frac{1}{\alpha}L)+\frac{1}{\alpha}I
\end{equation}
where $L$ is the discretized Laplacian operator, $\widetilde L^{-1}$ is an approximate inverse of $L$ based on a geometric multigrid solver, and $\alpha$ is a scalar parameter.
We use $\alpha = 16/h^2$ where $h$ denote the mesh spacing for the discretized problem.
It is an approximation to the largest eigenvalue of $L$.
In practice, we apply this preconditioner to a vector $\bf r$ by running a geometric multigrid V-cycle for the linear system
\begin{equation}
    L \bf u= \bf r
\end{equation}
over $n_l$ mesh levels with $\nu$ steps of Jacobi pre-smoothing and post-smoothing, with an initial trial solution $\bf u_0=\bf r/\alpha$.
We use $2\nu$ Jacobi steps on the coarsest level, which can be level $1$ if $n_l=1$.
This preconditioner was shown to enable mesh-independent convergence rates, in the sense that if the mesh used to solve a given problem is uniformly refined, the number of iterations needed for convergence does not change\cite{FATTEBERT2003}.

\section{Implementation}
\label{se:implementation}

Our implementation was written in C++ using Kokkos~\cite{kokkos2022}, a
programming model and a library for performance portability. Using Kokkos
reduced our development costs while enabling performance portability across
commodity and HPC systems. Kokkos abstracts common parallel patterns, including
loops, reductions, and scans (prefix sums), from the underlying hardware and
supports CPUs as well as Nvidia, AMD, and Intel GPUs through backends such as
OpenMP, CUDA, HIP, and SYCL. Consequently, the same code can target different
architectures by selecting the appropriate template arguments. Kokkos also
provides \texttt{View}, a multidimensional array abstraction whose memory
layout is adapted to the host or device memory space in which the data reside.
Kokkos also has full support both FP16 and BF16 precisions, which we took
advantage of.

We used \texttt{View} to store both multivectors as well as dense matrices.
Eigenvector storage, operator application, preconditioner application, and
internal solver calculations can use configurable or runtime precisions,
allowing the DFT proxy application to explore combinations of lower-precision
data and higher-precision computations.
Kokkos also provides some convenient functionalities for linear algebra.
We rely in particular on \texttt{subviews} to take a slice of a multidimensional array stored as a \texttt{View} and implement ``soft-locking''.

In our implementation, we also provided wrappers to several libraries, such as
\texttt{cuBLAS}/\texttt{rocBLAS}, \texttt{cuSOLVER}/\texttt{rocSOLVER}, and
LAPACK.
However, we relied on our own implementation of most of the BLAS
routines.
The main reason is the lack of full support for mixed precision in
the vendor libraries, as they lack matrix-matrix multiplication routine
\texttt{gemm} that can take two low precision matrices $A$ and $B$ and produce a
full FP64 precision matrix $C$, which is necessary for our purposes.

\section{Results}
\label{se:results}

To illustrate the mixed-precision LOBPCG algorithm described above, we focus on two applications: 
(i) the 3D Laplacian discretized by a standard finite difference seven point stencil in a cube, 
(ii) the Kohn-Sham equations of Density Functional Theory discretized by a fourth-order finite difference scheme.
Instead of reporting a single value for the error on an eigenvalue or for the number of iterations, when appropriate we report multiple values associated with different initial guesses for the eigenvectors in LOBPCG.
Indeed, some results may depend on that initial guess, in particular when convergence criteria are not very tight.

All experiments were run using a single Nvidia H100 GPU on ORNL Experimental Computing Laboratory~\cite{ExCL}.

\subsection{3D Laplacian}
\label{se:laplacian}

The finite difference discretization of the Laplacian operator in a cube, with zero Dirichlet boundary conditions, provides a good test problem for our LOBPCG implementation.
This is the problem used by Knyazev et al. in \cite{Knyazev2005,Knyazev2007} to demonstrate their LOBPCG implementation.
The exact eigenvalues of the second-order finite difference operator in exact arithmetic are known and given by
\begin{equation}
    \lambda_{i,j,k} =  
    \left[
    \frac{4}{h_x^2}\sin\left(\frac{i\pi}{2(n_x+1)}\right)^2
        + \frac{4}{h_y^2}\sin\left(\frac{j\pi}{2(n_y+1)}\right)^2
            + \frac{4}{h_z^2}\sin\left(\frac{k\pi}{2(n_z+1)}\right)^2
    \right]
\end{equation}
for an interior mesh $n_x\times n_y\times n_z$ and mesh spacings $h_x, h_y, h_z$,
for $1\leq i\leq n_x$, $1\leq j\leq n_y$ and $1\leq k\leq n_z$.
The boundary of the domain would correspond to indices $i,j,k$ of values $0$ or $n_\alpha+1, \alpha=x,y,z$.
Here we consider meshes with odd number of nodes in each direction, specifically of the form
\begin{equation}
    n_\alpha = 2^\ell \times n_{coarse}  -1
\end{equation}
so that they can be coarsened $\ell-1$ times by a factor two and remain valid interior meshes for zero Dirichlet boundary conditions with our multigrid preconditioner.

In practice, we focus on the case $h_x=h_y=h_z=1$ and a mesh of dimensions $n_x=n_y=n_z=127$.
We implemented both the second-order and fourth-order finite differences discretization.
The fourth-order scheme is numerically more efficient for the applied problems targeted in Section \ref{se:dft}.

\begin{figure}[ht!]
\centering
\includegraphics[scale=0.45]{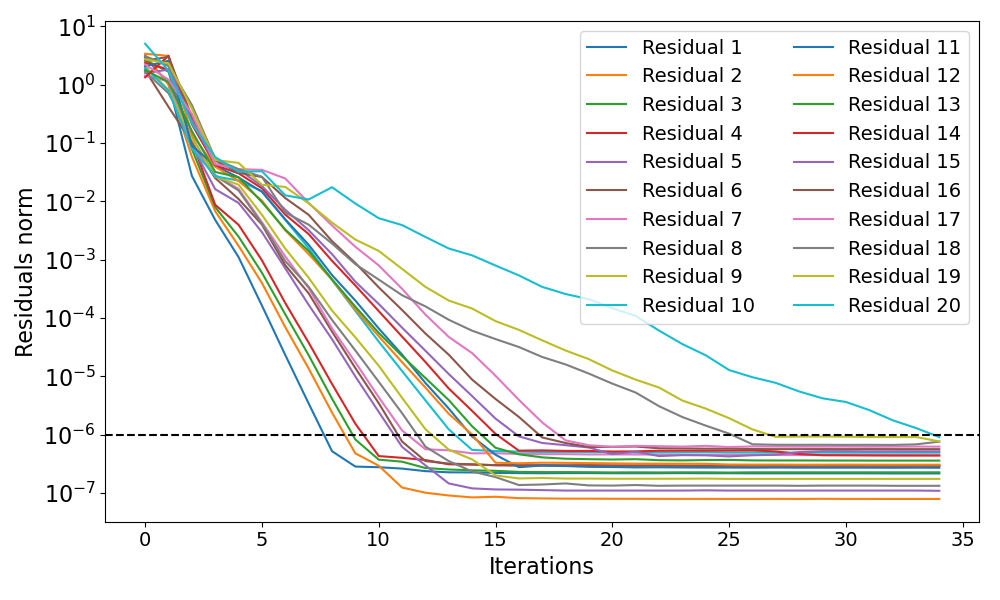}
\caption{Double precision LOBPCG convergence for the 4th order finite difference Laplacian on a mesh $127\times 127\times 127$ with a 5-level multigrid preconditioner.
}
\label{fig:conv_lobpcg}
\end{figure}

First we establish a baseline with the convergence rate for the fourth-order fully-FP64 LOBPCG solver.
We use $\nu = 4$ steps of pre-/post-smoothing.
The trial eigenvectors are all initialized with random values.
We show the results for a tolerance $10^{-6}$ in \cref{tab:lobpcg_double} for various number of levels in multigrid preconditioner.
Results are shown as a range of values as they depend on initial random guess for the trial eigenvectors.
Fig.~\ref{fig:conv_lobpcg} shows convergence of the residual norm associated with each eigenvector approximation, for one specific run with a 5-levels preconditioner.
This 5-level preconditioner appears optimal and will be used for the remaining numerical experiments in this section.

\begin{table}[t]
    \caption{Number of LOBPCG iterations required to achieve a tolerance of $10^{-6}$ to compute the smallest 20 eigenvalues of a fourth-order finite difference Laplacian in FP64, with various number of levels in preconditioner.
    Running without preconditioner requires over 1000 iterations.}
    \label{tab:lobpcg_double}
    \centering
    \begin{tabular}{lcccccc}
        \toprule
        \# preconditioner levels $l$ &
        1 & 2 & 3 & 4 & 5 & 6 \\
        \midrule
        \# LOBPCG iterations & 269--457 & 120--215 & 56--85 & 31-50 & 29--44 & 30--44 \\
        \bottomrule
    \end{tabular}
\end{table}

Next we evaluate the effect of using lower precision in the preconditioner.
We consider only one precision level to represent all the data (errors, residuals, matrix coefficients, ...) and compute all the operations in the whole multigrid preconditioner.
The results are show in \cref{tab:lobpcg_precond} and compare FP64 (baseline), FP32 and BF16 precision for the 5-levels multigrid preconditioner.
Using FP16 leads to a stagnation in convergence with residuals remaining well above convergence threshold.
We attribute this issue to the fact that low-precision iterate can stagnate when the residual is too small and is flushed to zero (underflow). 
This can happen for FP16, where the smallest positive normalized number is $x_{min}\simeq 6.1\times 10^{-5}$ and the preconditioner is not able to handle small corrections appropriately.
One remedy would be to appropriately rescale the residuals and corrections, before and after applying the preconditioning respectively.
On the other hand, without any code modifications, using BF16 works really well with its much wider range $x_{min}\simeq 1.18\times 10^{-38}$, and convergence rate is almost unchanged compared to using FP64.
Using FP32 for the preconditioner leads to the exact same convergence rate as using FP64.

\begin{table}[t]
    \caption{Number of LOBPCG iterations to achieve a tolerance of $10^{-6}$ to compute the smallest 20 eigenvalues of a fourth-order finite difference Laplacian in FP64 and FP32. Here, the multigrid preconditioner uses five levels with various levels of precision.
    The range of value indicates the range of results over 20 runs with different initial random seeds.
    For a given random seed, the number of iterations are exact matches for preconditioning in FP64 and FP32, but vary for BF16.}
    \label{tab:lobpcg_precond}
    \centering
    \begin{tabular}{ccccc}
        \toprule
        \multirow{2}{*}{} & 
        \multicolumn{4}{c}{Preconditioner precision} \\
        \cmidrule(lr){2-5}
        & FP64 & FP32 & FP16 & BF16 \\
        \midrule
        \# LOBPCG iterations (FP64) & 29--44 & 29--44 & FAIL & 31--40 \\
        \# LOBPCG iterations (FP32) &        & 29--46 &      & 31--44 \\
        \bottomrule
    \end{tabular}
\end{table}

\begin{figure}[ht!]
\centering
\includegraphics[scale=0.45]{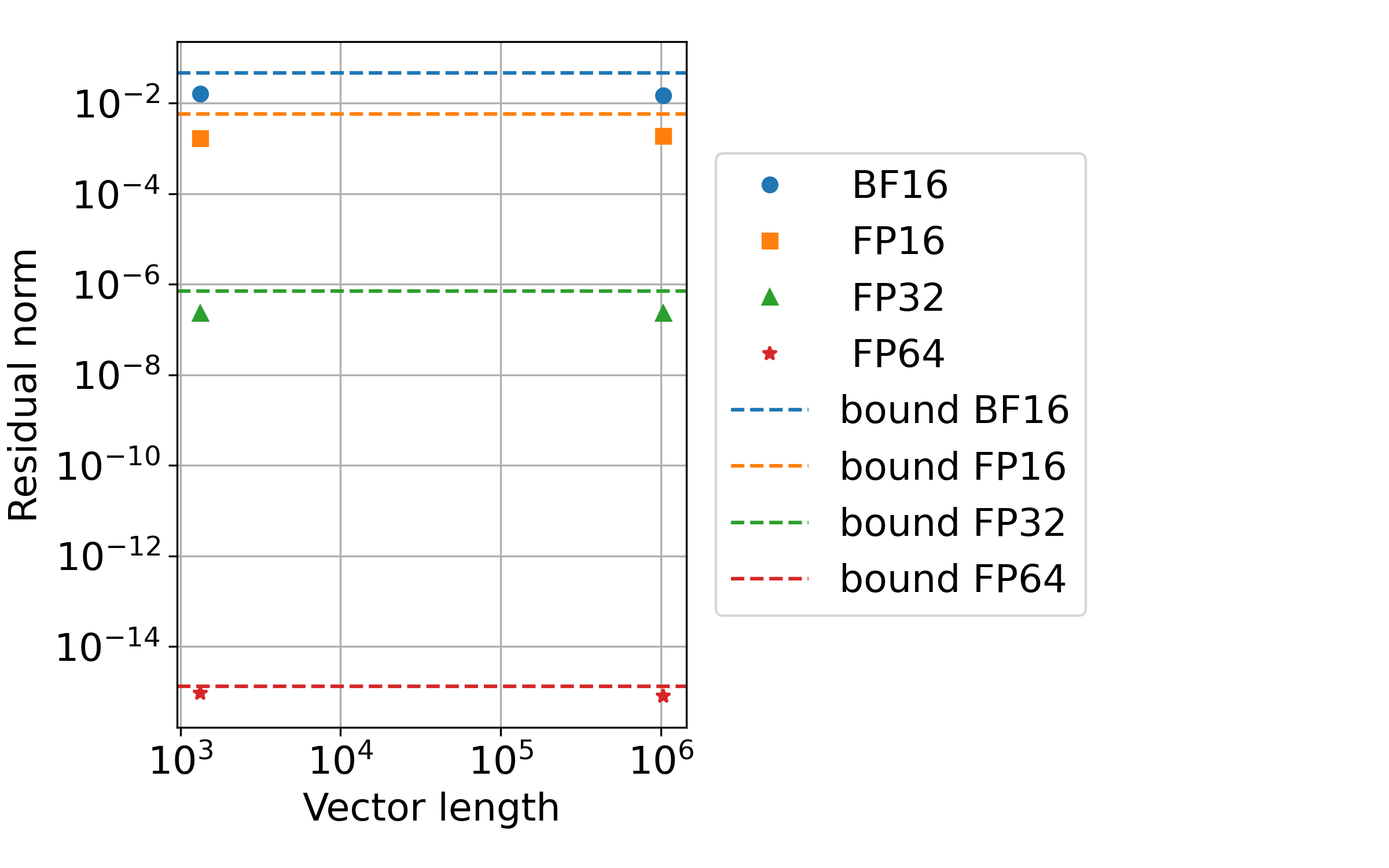}
\caption{Residual norms for eigenfunction associated with the smallest eigenvalue of the 7-points Laplacian operator represented in finite precision.
}
\label{fig:corollary}
\end{figure}

Next we verify Corollary \ref{th:co1} by computing the residual of the eigenvalue problem 
$$
-\nabla^2 u = \lambda u
$$
for the exactly known eigenfunction associated with the smallest eigenvalue of the second-order 7-points finite difference discretization of $-\nabla^2$.
In this case the largest eigenvalue $\lambda_{max}$ is bounded by
$12$ which we use for our estimate of $s(A)\simeq \lambda_{max}$.
Results in \cref{fig:corollary} show that the computed residuals for precision BF16, FP16, FP32, and FP64 indeed satisfy the inequality (\ref{eq:cor}).

The following set of numerical experiments consist in lowering the precision of the multivectors.
The results shown in \cref{fig:corollary} indicate that a residual tolerance of $10^{-6}$ is still achievable with eigenvectors in FP32.
In practice, we are indeed able to converge LOBPCG with multivectors in FP32 to that tolerance, both with a preconditioner in FP32 and in BF16.
In addition, results in \cref{tab:lobpcg_precond} show very little effect on convergence rates.
For a given initial guess (same random seed), numbers of iterations to convergence vary by $+/-3$ at most.

\begin{figure}[ht!]
\centering
\includegraphics[scale=0.35]{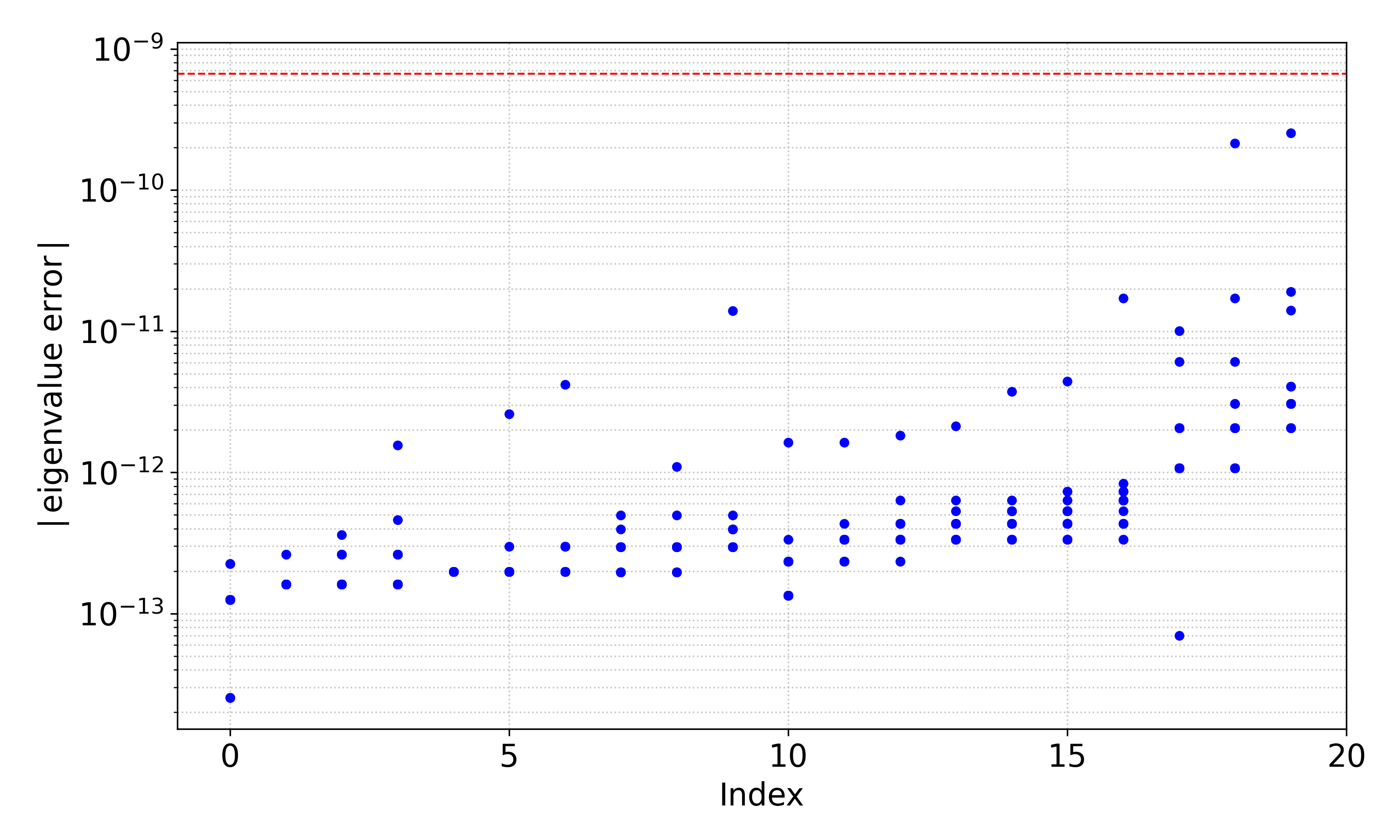}
\caption{Error introduced on the 20 lowest eigenvalues of the second order finite difference Laplacian using a FP32 representation for the multivectors, compared to the exact analytical solution.
}
\label{fig:fp32_eigenvalues}
\end{figure}

\cref{fig:fp32_eigenvalues} shows the error on the eigenvalues when solving for the smallest 20 eigenvalues of the Laplacian using FP32 eigenvectors.
Here a second order 7-point stencil is used on an interior mesh $127\times 127\times 127$ and the computed eigenvalues obtained over 20 runs with different initial guesses are compared to the exact analytical values.
A residual tolerance $\tau=10^{-6}$ is used.
The theoretical error bound associated with this problem, Eq.~ (\ref{eq:residual_error}), shown as a horizontal red dashed-line, was computed with $\|R\|_2=6.3\times 10^{-7}$, the smallest measured value among the 20 runs.
The errors fall below this theoretical threshold, even though the finite precision arithmetic operations involved in evaluating the eigenvalues and residuals associated with the FP32 eigenvectors introduce some extra errors in both the estimates and the residuals.
The maximum relative error over all the eigenvalues and all the runs is $2.5\times 10^{-8}$.

\begin{figure}[ht!]
\centering
\includegraphics[scale=0.35]{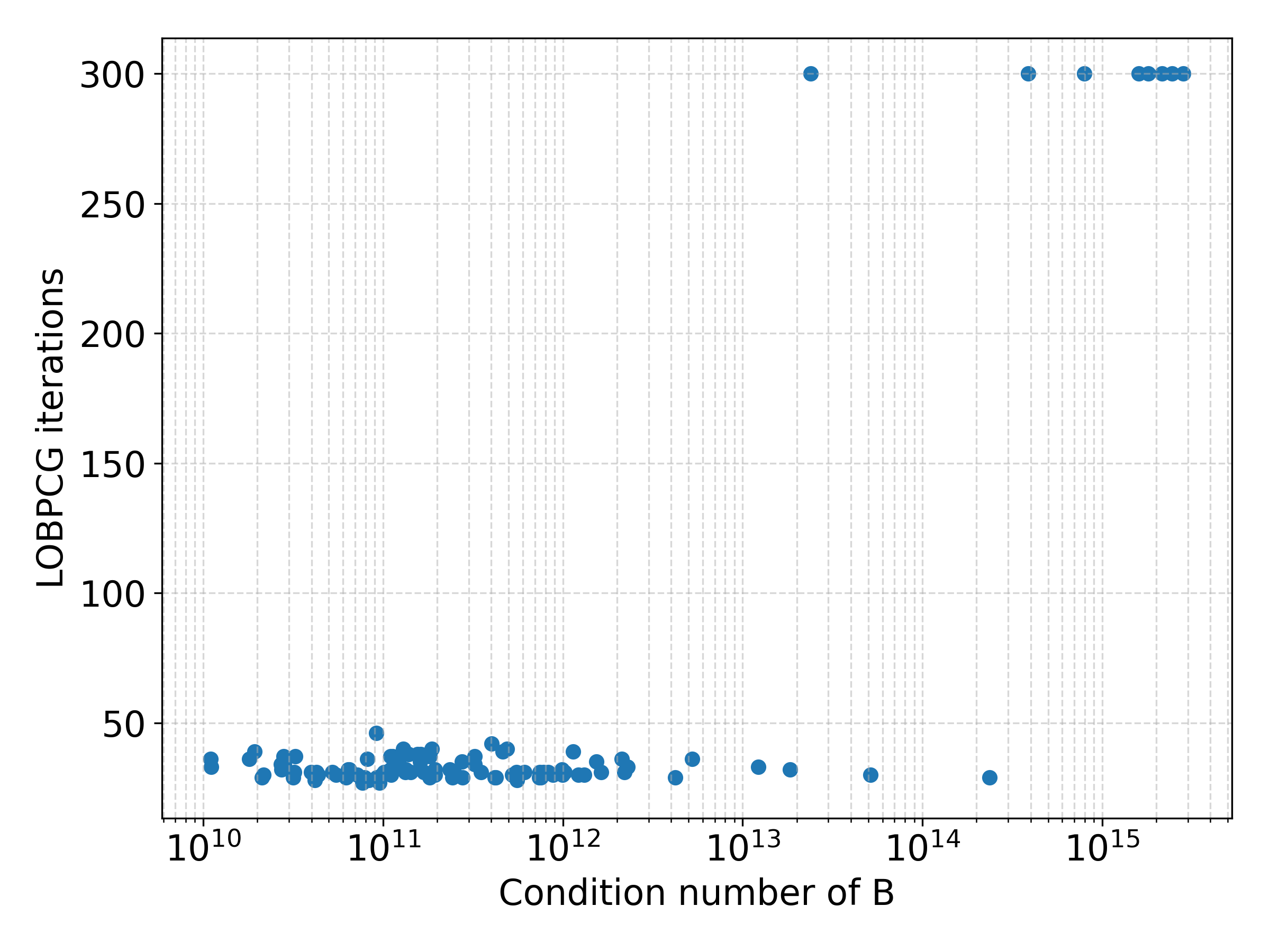}
\caption{Number of LOBPCG iterations required to achieve convergence for the fourth-order finite difference Laplacian with FP32 eigenvectors and FP32 preconditioner for 100 runs with Algorithm \ref{alg:lobpcg} and different initial guesses.
The x-axis shows the largest condition number of the Gram matrix $M$ measured during each run.
A number of iterations of 300 indicates that the run did not reach convergence before the allowed maximum number of iterations.
}
\label{fig:cond_number}
\end{figure}

The caveat with FP32 eigenvectors is that not all runs converge using the original LOBPCG workflow.
For the Laplacian problem discussed here, we observe in particular an 8\% failure rate for FP32 eigenvectors with FP32 preconditioner.
Failure here usually means stagnation and lack of convergence to the solution.
As demonstrated in \cref{fig:cond_number}, these failures are highly correlated with high condition numbers temporarily reached during the iterative process for the Gram matrix $M$.
While the Rayleigh-Ritz solver is numerically stable enough to solve that problem for the condition numbers measured here, the vectors reconstructed from the Ritz vectors are not necessarily good.
This is similar to the error made in orthogonalizing vectors in FP32 (Eq.~\ref{eq:error_q}).
In LOBPCG, the main issue is maintaining consistency between the multivectors $AX$, $AP$ and $X$, $P$.
We propose to fix this problem by reapplying the operator $A(\cdot)$ to update $AX$ and $AP$ in LOBPCG instead of using the original matrix-product recursion update (see Algorithm \ref{algo:modA}).
If the cost of reapplying the operator $A(\cdot)$ is high, this fix can be restricted to a single LOBPCG iteration, essentially replacing the update of $AX$ and $AP$ between two consecutive calls to Rayleigh-Ritz by explicit calls to $A(X)$ $A(P)$ when $cond(M)$ is higher than a specified threshold.
In practice a threshold of $10^{8}$ works well and is reached only once or twice during a full LOBPCG solve.
Note that numerical sensitivity of recomputing $AX$ and $AP$ has been discussed by Nottoli et al. \cite{nottoli2023} with a possible alternative solution.

\subsection{Density Functional Theory}
\label{se:dft}
Density Functional Theory (DFT) is a very popular model to calculate the quantum electronic structure of molecules or materials (see \cite{Saad2010} for instance).
This model simplifies the problem of solving the Schr\"odinger equation for $N$ electrons in a high-dimensional space ($3N$) into a 3D eigenvalue problem for $N$ eigenpairs.
In this model, the operator (Hamiltonian) is non-linear, leading to iterative solvers with an outer loop updating the Hamiltonian, and an inner loop updating the eigenfunctions (often referred to as {\it self-consistent} iterations).
Here we will ignore the outer loop and focus on the iterative eigensolver for the linear operator in the inner loop.
We will use the Hamiltonian operator obtained at the end of a full DFT computation as the linear operator for which we will compute the eigenpairs associated with the lowest eigenvalues.

We will focus on Hamiltonian matrices resulting from finite difference discretizations on uniform meshes.
For that we use a pseudopotential approach for modeling atomic cores.
By replacing the singular potential of nuclei with much smoother functions in the vicinity of the core of an atom, it allows a wider range of numerical discretizations of the problem, including the finite difference approach we use here.
More specifically, we use the GTH norm conserving pseudopotentials proposed by Goedecker, Teter and Hutter \cite{Goedecker1996}.
We will target problems involving Lithium atoms, which is one of the few pseudopotential in this category which can be represented by a simple analytical function of the radial distance from the atomic center
\begin{equation}\label{eq:vloc}
    V_{loc}(r) = exp\left[-\frac{1}{2}\left(\frac{r}{r_{loc}}\right)^2\right]
    \times \left[C_1+C_2\left(\frac{r}{r_{loc}}\right)^2+C_3\left(\frac{r}{r_{loc}}\right)^4+C_4\left(\frac{r}{r_{loc}}\right)^6\right]
\end{equation}
We will use the parameterization of this potential for Lithium as published by Krack \cite{krack2005}, that is
$r_{loc}=0.4$,
$C_1=-14.081155$, $C_2=9.626220$, $C_3=-1.783616$, $C_4=0.085152$.\footnote{
Note that the additional $erf()$ term shown in Ref.~\cite{krack2005} is not included here as it is exactly canceled by a neutralizing Gaussian charge and absorbed into the Coulomb interaction (see \cite{FATTEBERT2003} for details).}

We target Lithium clusters made of up to 40 atoms, and for which the atomic configuration has been published.
Specifically, we use the atomic clusters \ce{Li20} \cite{Hu2016} and \ce{Li40} \cite{Manna2023}, for which the number of eigenpairs to be computed is 30 and 61 respectively.
For these test problems, we solve the eigenvalue problem (in atomic units --- a.u.)
\begin{eqnarray}
    [ -\nabla^2 + V({\bf r}) ] \psi({\bf x}) = \lambda \psi({\bf r}), \; && {\bf r} \in\Omega
    \\
    \psi({\bf r}) = 0, \; && {\bf r} \in\partial\Omega
\end{eqnarray}
Once discretized by finite differences, the potential $V({\bf x})$ becomes simply a diagonal term added to the finite difference stencil for the Laplacian.
For these applications, we use a 4-th order finite difference scheme (five-point stencil in each direction).
The total potential $V$, in addition to the $V_{loc}$ contribution from each atom, includes the DFT Hartree and exchange-correlation contributions.\footnote{Here we use the PBE exchange-correlation functional \cite{PBE}}
The converged potential $V$ is obtained from the finite difference DFT code {\it MGmol}~\cite{MGmol}.

We use a mesh spacing $h=0.18125$ a.u.
Compared to the Laplacian problem in the previous section which used $h=1$, this scales up the largest eigenvalue by a factor $1/h^2 \simeq 30$.
Therefore, we will use a residual tolerance $\tau=3\times 10^{-5}$ to have results comparable with Section~\ref{se:laplacian}
The addition of the potential $V({\bf r})$, mostly negative, also lowers the lowest eigenvalues into negative values.

\begin{figure}[ht!]
\centering
\includegraphics[scale=0.45]{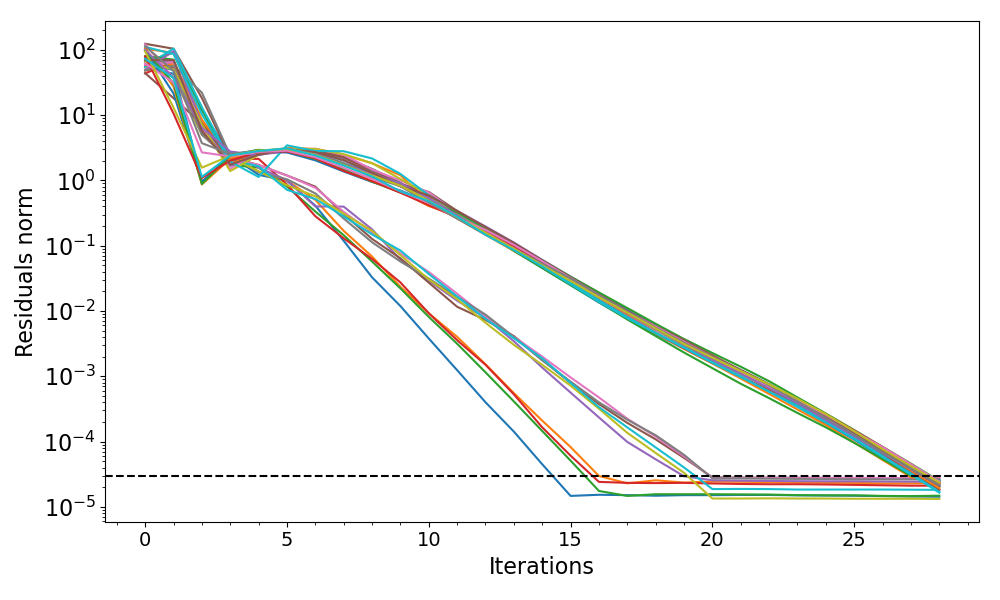}
\caption{Illustration of LOBPCG convergence in FP64 for the residuals associated with the lowest 30 eigenvalues for the 4-th order finite difference \ce{Li20} Hamiltonian.
Mesh $160\times 160\times 160$, 4-levels multigrid preconditioner and residual tolerance $\tau=3\cdot10^{-5}$.
}
\label{fig:conv_lobpcg_li20}
\end{figure}

\cref{tab:lobpcg_double_li20} shows the number of LOBPCG iterations requires to converge for the non-mixed precision, FP64 case as a function of the number of levels used in the multigrid preconditioner.
It shows that four levels is optimal, and this is the number that will be used for the mixed-precision numerical experiments.
\cref{fig:conv_lobpcg_li20} illustrates the LOBPCG convergence for the non-mixed precision, FP64 case for that optimal number of levels.

\begin{table}[t]
    \caption{Number of LOBPCG iterations to achieve a tolerance of $3\times 10^{-5}$ in double precision for the DFT problem \ce{Li20}, with various number of levels in preconditioner.
    Convergence without a preconditioner requires over 1000 iterations on average.}
    \label{tab:lobpcg_double_li20}
    \centering
    \begin{tabular}{lccccc}
        \toprule
        \# preconditioner levels $l$ &
        1 & 2 & 3 & 4 & 5 \\
        \midrule
        \# LOBPCG iterations & 157--208 & 68--85 & 32--39 & 28--29 & 39--41 \\
        \bottomrule
    \end{tabular}
\end{table}

Next we look at mixed-precision convergence.
\cref{tab:lobpcg_precond_li20} shows the number of iterations required to reach convergence as a function of the preconditioner precision, with FP64 eigenfunctions.
It clearly demonstrates how using lower precision in the preconditioner does not negatively affect convergence.

\begin{table}[t]
    \caption{Number of LOBPCG iterations to achieve a tolerance of $3\times 10^{-5}$ to compute the smallest 30 eigenvalues of the 4-th order finite difference \ce{Li20} Hamiltonian on a mesh $160\times 160\times 160$ with various levels of precision in a 4-levels multigrid preconditioner.
    The range of value indicates the range of results over 20 runs with different initial random seeds.}
    \label{tab:lobpcg_precond_li20}
    \centering
    \begin{tabular}{lcccc}
        \multirow{2}{*}{} & \multicolumn{3}{c}{Preconditioner precision} \\
        \cmidrule(lr){2-4}
        & FP64 & FP32 & BF16 \\
        \midrule
        \# LOBPCG iterations & 28--29 & 28--29 & 29 \\
        \bottomrule
    \end{tabular}
\end{table}

\begin{figure}[ht!]
\centering
\includegraphics[scale=0.45]{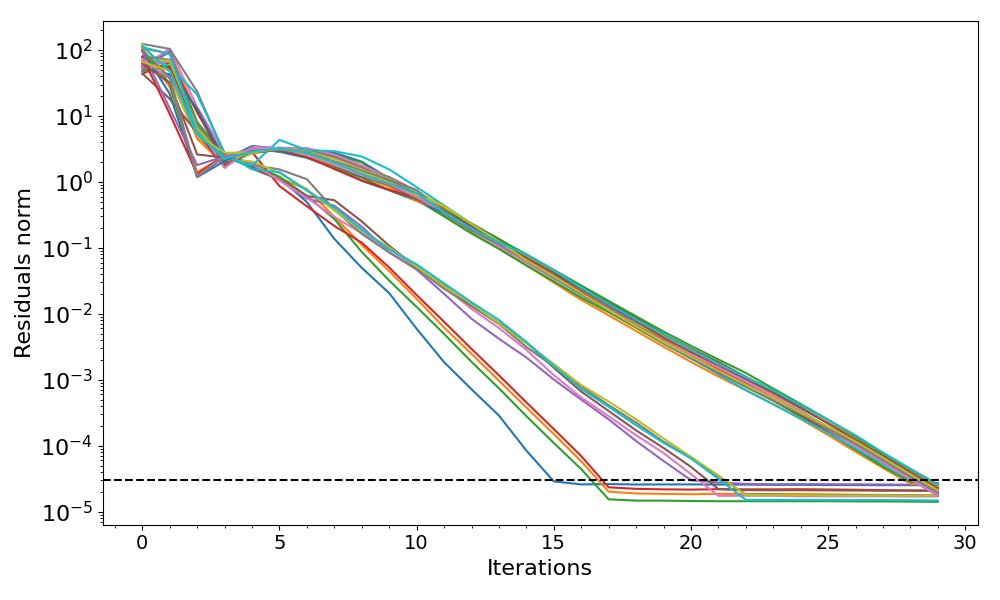}
\caption{LOBPCG convergence of the 30 residuals associated with the lowest 30 eigenvalues for the 4-th order finite difference \ce{Li20} Hamiltonian as in \cref{fig:conv_lobpcg_li20}, but using FP32 for the multivectors and BF16 for the preconditioner.
Mesh is $160\times 160\times 160$ with a 4-levels multigrid preconditioner.
}
\label{fig:conv_lobpcg_li20_fp32}
\end{figure}

\begin{figure}[ht!]
\centering
\includegraphics[scale=0.4]{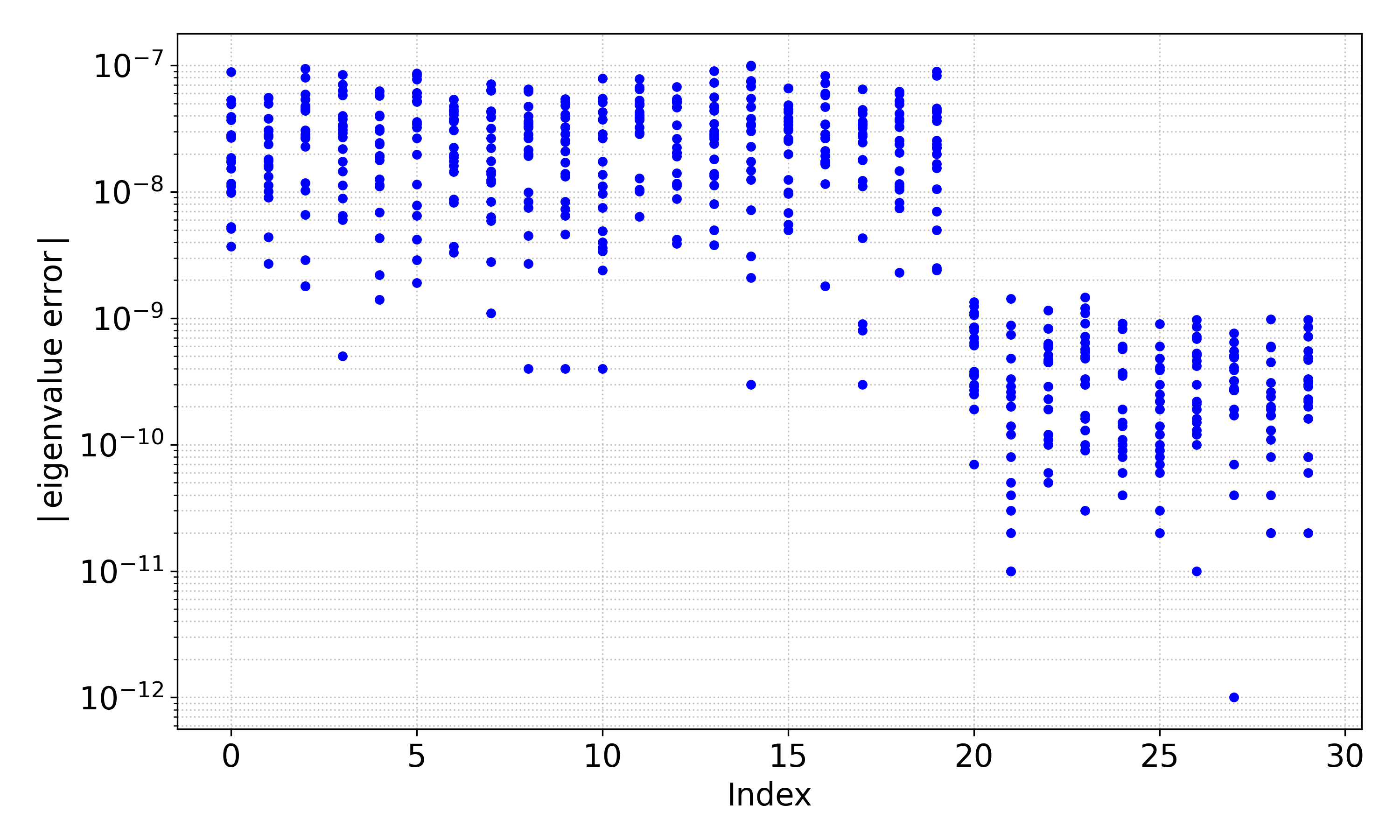}
\caption{Error introduced on the 30 lowest eigenvalues of the 4-th order finite difference \ce{Li20} Hamiltonian using FP32 for the multivectors, compared to a tightly converged solution with FP64 eigenvectors.
The maximum relative error is $2.2\times 10^{-8}$.
}
\label{fig:li20_fp32_eigenvalues}
\end{figure}

When using FP32 eigenvectors, similar to the previous numerical tests involving the Laplacian alone, we observe a 15\% failure rate for FP32 multivectors when combined with BF16 preconditioner.
We attribute these failures again to the inability of LOBPCG to accurately update the multivectors when the Gram matrix $M$ is ill-conditioned in the Rayleigh-Ritz procedure, and apply the same remedy of recomputing $AX$ and $AP$ with $A(X)$ and $A(P)$ (Algorithm~\ref{algo:modA}) when the condition number of $M$ goes above $10^8$. The final algorithm is shown in \Cref{alg:lobpcg_mixed}.
An example of LOBPCG convergence for this mixed-precision case is shown in \cref{fig:conv_lobpcg_li20_fp32}.
Resulting errors on the eigenvalues compared to using FP64 eigenvectors are shown in \cref{fig:li20_fp32_eigenvalues}.
The maximum relative error on all the eigenvalues is $3\times 10^{-8}$.

\begin{algorithm}[ht]
\caption{Mixed precision LOBPCG algorithm}
\label{alg:lobpcg_mixed}
\footnotesize
\begin{algorithmic}[1]
\algtext*{EndIf} 
\Require Block size $m$, initial $X\in\mathbb{R}^{n\times m}$ (linearly independent),
        operator $A(\cdot)$, preconditioner $T(\cdot)$,
        tolerance \texttt{tol}, \texttt{max\_iterations}, tolerance $\kappa_{max} = 10^8$
\Ensure Approximate eigenpairs $(X,\Lambda)$ for $AX = X\Lambda$ (smallest $m$)

\State Allocate multivectors $W,P,AX,AW,AP \in \mathbb{R}^{n\times m}$

\State $R \gets \mathrm{chol}(X^{T}X)$, $X \gets X R^{-1}$
\Comment{orthonormalize $X$}
\State $I \gets \{1,2,\dots,m\}, \kappa \gets 0$
\For{$k = 0,1,\dots,\texttt{max\_iterations}$}
    \If{$k=0$}
        \State $AX \gets A(X)$
    \Else
        \State $W_{I} \gets T(W_{I})$ \Comment{precondition residuals}
        \State $R \gets \mathrm{chol}(W_{I}^{T}W_{I})$, $W_{I} \gets W_{I}R^{-1}$
        \Comment{orthonormalize $W_I$}
        \State $AW_{I} \gets A(W_{I})$
        \If{$k>1$}
            \State $R \gets \mathrm{chol}(P_{I}^{T}P_{I})$, $P_{I} \gets P_{I}R^{-1}$
            \Comment{orthonormalize $P_I$}
            \If{$\kappa < \kappa_{max}$}
              \State $AP_{I} \gets AP_{I}R^{-1}$
            \Else
              \State $AP_I\gets A(P_I)$
            \EndIf
        \EndIf
    \EndIf

    \If{$k>1$} \Comment{build $(m+2|I|) \times (m+2|I|)$ matrices }
        \State
        $\mathrm{K} \gets
        \begin{bmatrix}
        X^{T}AX & X^{T}AW_{I} & X^{T}AP_{I}\\
        W_{I}^{T}AX & W_{I}^{T}AW_{I} & W_{I}^{T}AP_{I}\\
        P_{I}^{T}AX & P_{I}^{T}AW_{I} & P_{I}^{T}AP_{I}
        \end{bmatrix}$
        \State
        $\mathrm{M} \gets
        \begin{bmatrix}
        X^{T}X & X^{T}W_{I} & X^{T}P_{I}\\
        (X^{T}W_{I})^{T} & W_I^{T}W_I & W_{I}^{T}P_{I}\\
        (X^{T}P_{I})^{T} & (W_{I}^{T}P_{I})^{T} & P_I^{T}P_I
        \end{bmatrix}$

    \ElsIf{$k>0$} \Comment{build $(m+|I|) \times (m+|I|)$ matrices}
        \State
        $\mathrm{K} \gets
        \begin{bmatrix}
        X^{T}AX & X^{T}AW_{I}\\
        W_{I}^{T}AX & W_{I}^{T}AW_{I}
        \end{bmatrix}$,
        $\mathrm{M} \gets
        \begin{bmatrix}
        X^{T}X & X^{T}W_{I}\\
        (X^{T}W_{I})^{T} & W_I^{T}W_I
        \end{bmatrix}$
    \Else \Comment{build $m\times m$ matrices}
        \State
        $\mathrm{K} \gets
        \begin{bmatrix}
        X^{T}AX
        \end{bmatrix}$,
        $\mathrm{M} \gets
        \begin{bmatrix}
        I
        \end{bmatrix}$
\EndIf

    \State Solve Rayleigh-Ritz problem $\mathrm{K}\,Y = \mathrm{M}\,Y\,\Lambda$
    \State Keep $m$ smallest eigenvalues in diagonal $\Lambda$ and corresponding columns of $Y$
    \State $\kappa \gets cond(M)$

    \If{$k>1$}
        \State Partition $Y$ into three blocks
        $Y = \begin{bmatrix}Y_x\\ Y_w\\ Y_p\end{bmatrix}$ associated with $X, W_I, P_I$
        \State $P \gets W_IY_w + P_IY_p$
        \State $X \gets XY_x + P$
        \If{$\kappa < \kappa_{max}$}
          \State $AP \gets AW_IY_w + AP_IY_p$
          \State $AX \gets AXY_x + AP$
        \Else
          \State $AX \gets A(X)$ \Comment{no $AP$ update needed}
        \EndIf
    \ElsIf{$k>0$}
        \State Partition $Y$ into two blocks
        $Y = \begin{bmatrix}Y_x\\ Y_w\end{bmatrix}$ associated with $X, W_I$
        \State $P \gets W_IY_w$
        \State $X  \gets XY_x + P$
        \If{$\kappa < \kappa_{max}$}
          \State $AP \gets AW_IY_w$
          \State $AX \gets AXY_x + AP$
        \Else
          \State $AX \gets A(X)$ \Comment{no $AP$ update needed}
        \EndIf
    \Else
        \State $X  \gets XY$, $AX \gets AXY$
    \EndIf

    \State $W \gets AX - X\Lambda$ \Comment{evaluate residuals}
    \State Set $I=\{j\in\{1,\dots,m\} \mid \lVert W_j\rVert > \texttt{tol}\}$
    \Comment update active set $I$
    \State \textbf{if} $I=\emptyset$
        \textbf{break}
\EndFor

\end{algorithmic}
\end{algorithm}

For DFT problems, in addition to looking at the accuracy of the eigenvalues, we examine the accuracy of a physical quantity of interest in first-principles molecular dynamics: the forces acting on the atoms.
From a computational point of view, those are simply the derivatives of the total energy with respect to the atomic coordinates.
Forces, like the energy, can be decomposed into multiple components associated with the various physical terms describing the physics of a system of interacting particles.
Here we focus on the main force component that depends on the eigenfunctions of the Hamiltonian operator.
More specifically, that component depends on the eigenfunctions through the electronic density field whose value at position ${\bf r}$ is given by
\begin{equation}
    \rho({\bf r})=\sum_{i=1}^m |\psi_i({\bf r})|^2.
\end{equation}
Force components can be written as
\begin{equation}\label{eq:F}
    F_{\rho,a,\alpha} = -\int_\Omega \rho({\bf r}) \frac{\partial V_{ps}}{\partial {\bf R}_{a,\alpha}} d\bf x.
\end{equation}
for $\alpha=x,y,z$, for an atom $a$ located at position ${\bf R}_a$.
Here $V_{ps}$ is given by
\begin{equation}
    V_{ps}({\bf r}) = \sum_{a=1}^{N_{atoms}} V_{loc}(\|{\bf r-R}_a\|_2)
\end{equation}
Given the analytical form of $V_{loc}$ (see Eq.~\ref{eq:vloc}), the partial derivatives of $V_{ps}$ can be computed analytically and the accuracy of (\ref{eq:F}) is only determined by the accuracy of $\rho$, and thus the eigenfunctions $\psi_i, i=1,\dots,n$.

We first compute reference results for these quantities with a full FP64 LOBPCG solver.
With a residual tolerance $\tau=3\times 10^{-5}$, the 3D vectors $F_{\rho,i}$ differ in norm by up to $2\times10^{-5}$ from run to run with different initial guesses.
This is below the tolerance of $4\times10^{-5}$ typically used in practical applications, showing that $\tau=3\times10^{-5}$ is a sufficiently tight tolerance for this application.
To establish a better reference result to compare with however, we run the double precision algorithm with a tighter tolerance $\tau=3\times 10^{-8}$.
This leads to consistent results within $O(10^{-7})$ from each other, which can be used as a reference for lower precision numerical experiments.

\begin{figure}[ht!]
\centering
\includegraphics[scale=0.45]{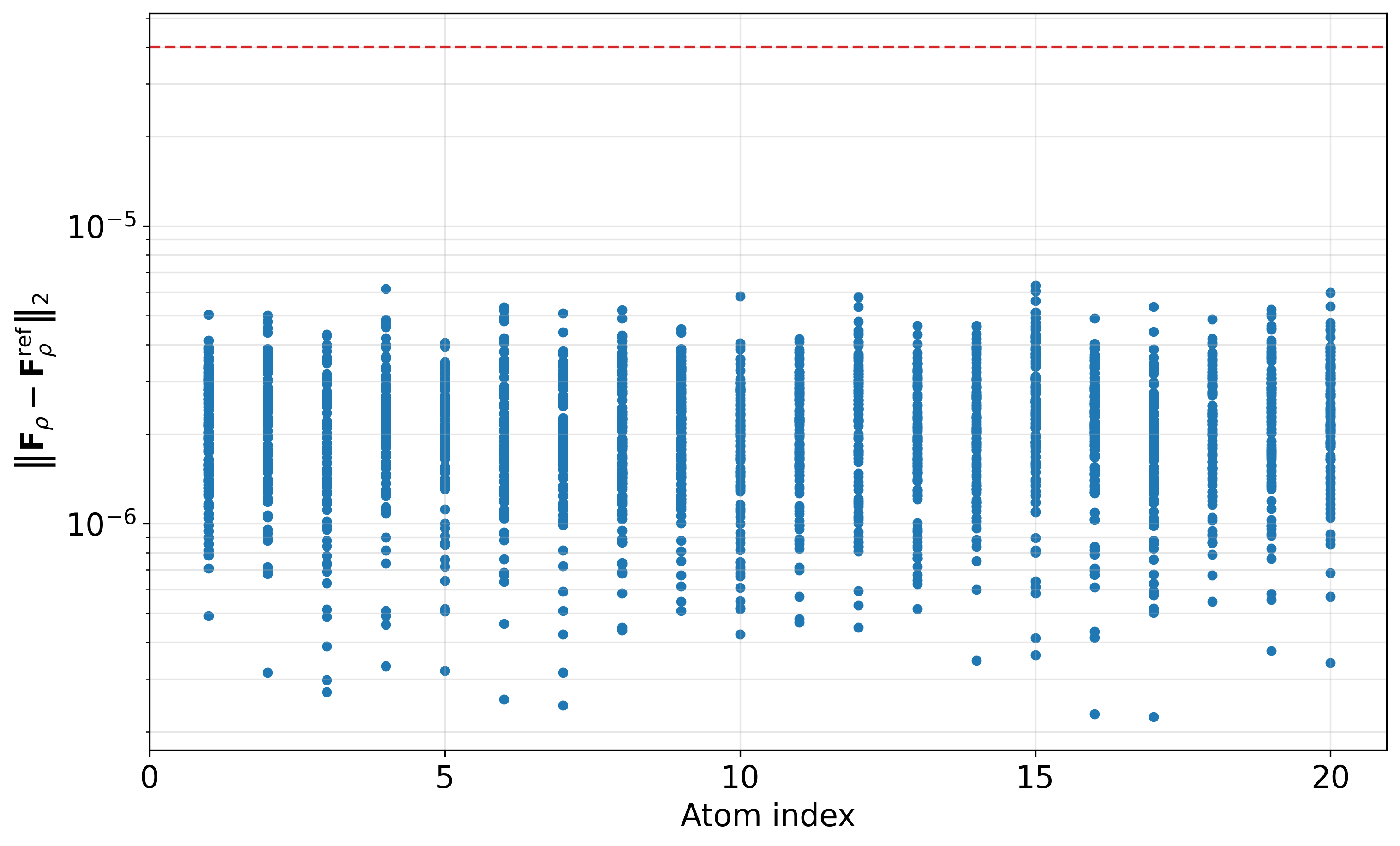}
\caption{Error on forces components in \ce{Li20} application using FP32 eigenvectors and BF16 preconditioner.
The dashed red line indicates the value of the a posteriori error estimate (\ref{eq:residual_error}) used on forces in practical applications.
}
\label{fig:forces_li20}
\end{figure}

We then compare the solutions of a series of solves with FP32 eigenvectors and BF16 preconditioner to this reference data.
Results are shown in \cref{fig:forces_li20}.
What this plot shows in particular is that the errors on these force components are well below what is considered a negligible error for these applications.

\begin{figure}[ht!]
\centering
\includegraphics[scale=0.45]{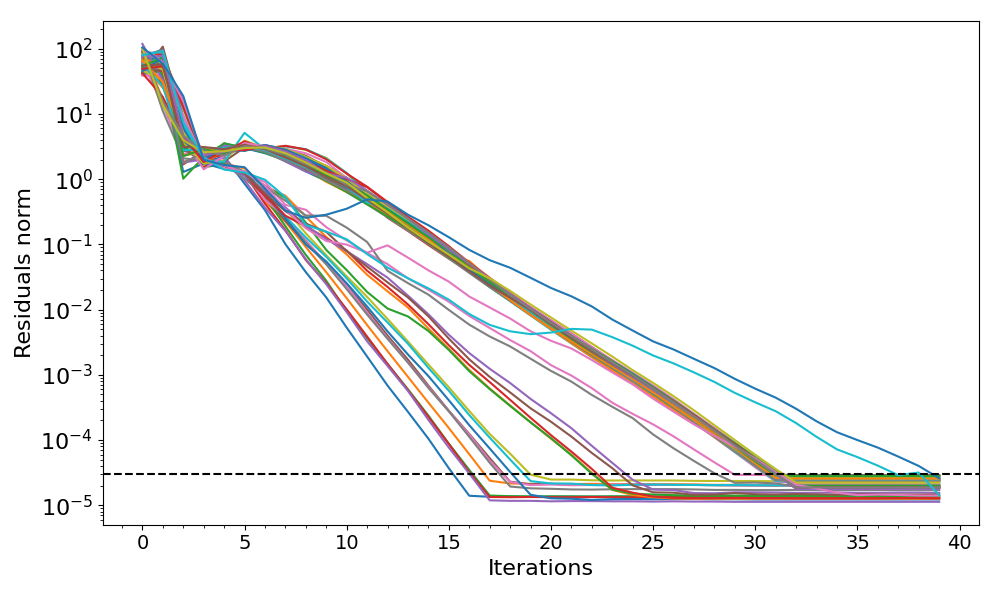}
\caption{LOBPCG convergence of the 61 residuals associated with the lowest 61 eigenvalues for the 4-th order finite difference \ce{Li40} Hamiltonian using FP32 for the multivectors and BF16 for the preconditioner.
Mesh is $224\times 224\times 224$ with a 4-levels multigrid preconditioner.
}
\label{fig:conv_lobpcg_li40_fp32}
\end{figure}

Finally, we show in \cref{fig:conv_lobpcg_li40_fp32} the mixed-precision LOBPCG convergence for a larger problem: \ce{Li40}.
This is again for FP32 eigenvectors and BF16 preconditioner.
For this specific problem, the gap between eigenvalue 60 and 61 vanishes, and thus 61 eigenvalues are included in the search space, instead of the minimum three eigenvalues per pair of atoms required for smaller problems.
The number of LOBPCG iterations needed to converge this problem ranges from 32 to 39, based on 30 runs with different random initial guesses.

\section{Concluding remarks}

The numerical results shown in this paper demonstrate that reduced numerical precision can be used in some parts of the LOBPCG algorithm and still lead to accurate solutions, without affecting convergence rate in any meaningful way, at least for a class of eigenvalue problems.
In particular, we are able to get very good accuracy and convergence rates for an FP32 representation of the eigenvectors and a geometric multigrid preconditioner in BF16.
Success however relies on carefully handling some key part of the algorithm, and some algorithmic modifications described in this paper.

While we focused here on accuracy and convergence, performance benefits of mixed-precision remain to be explored.
One issue there is that a block algorithm like LOBPCG, by design, relies heavily on BLAS3 operations, specifically dense matrix-matrix multiplications (GEMM).
These typically represent the computationally dominating cost in a LOBPCG iteration, especially in the context of this paper where the cost of the preconditioner is quite small.
Unfortunately, at the time of this writing, major BLAS libraries implementations do not offer the mixed-precision functionalities needed to take full advantage of the mixed-precision options proposed above, in particular on GPUs.
The lack of mixed-precision \texttt{gemm} implementation with FP32 and FP64 arguments in both \texttt{cuBLAS} and \texttt{rocBLAS} was particularly detrimental.
We believe that the benefits of the mixed-precision approach described in this paper will become more significant when optimized mixed-precision versions of BLAS libraries will become widely available.

The numerical tests presented in this paper have been limited to a couple of applications.
We expect however a wider range of applications to benefit from using lower precision eigenvectors, even though accuracy assessment may need to be done for each application since accuracy requirements are very application dependent.


\section*{Acknowledgment}
Research sponsored by the Laboratory Directed Research and Development Program of Oak Ridge National Laboratory, managed by UT-Battelle, LLC, for the US Department of Energy.
This research used resources of the Experimental Computing Laboratory (ExCL) at the Oak Ridge National Laboratory, which is supported by the Office of Science of the U.S. Department of Energy under Contract No. DE-AC05-00OR22725.

The authors used AI tools (OpenAI ChatGPT) to get technical feedback about early versions of their manuscript, such as pointing at inconsistencies and identifying gaps in presentation, as well as to generate python scripts used to plot numerical results.
None of the feedback generated was included directly in the manuscript, nor was any figure or software implementing the algorithms discussed in manuscript directly generated by any AI tool.
The authors assume responsibility for all content.

\ifjournal
\else
  \bibliographystyle{apalike}
\fi
\bibliography{references}

@article{lobpcg,
author = {Knyazev, Andrew V.},
title = {Toward the Optimal Preconditioned Eigensolver: Locally Optimal Block Preconditioned Conjugate Gradient Method},
journal = {SIAM Journal on Scientific Computing},
volume = {23},
number = {2},
pages = {517-541},
year = {2001},
doi = {10.1137/S1064827500366124}
}

@article{Knyazev2007,
	title = {Block {Locally} {Optimal} {Preconditioned} {Eigenvalue} {Xolvers} ({BLOPEX}) in {Hypre} and {PETSc}},
	volume = {29},
	issn = {1064-8275},
	doi = {10.1137/060661624},
	number = {5},
	journal = {SIAM Journal on Scientific Computing},
	publisher = {Society for Industrial and Applied Mathematics},
	author = {Knyazev, A. V. and Argentati, M. E. and Lashuk, I. and Ovtchinnikov, E. E.},
	year = {2007},
	pages = {2224--2239}
}

@article{Knyazev2005,
author={Knyazev, Andrew and Argentati, Merico},
title="Implementation of a preconditioned eigensolver using Hypre",
journal={Department of Mathematics, University of Colorado at Denver},
year={2005}
}

@article{kressner2023,
author={Kressner, D. and Ma, Y. and Shao, M.},
title={A mixed precision {LOBPCG} algorithm},
journal={Numerical Algorithms},
volume=94,
pages={1653–1671},
year=2023,
doi={10.1007/s11075-023-01550-9}
}

@incollection{FATTEBERT2003,
title = {Finite difference methods for ab initio electronic structure and quantum transport calculations of nanostructures},
series = {Handbook of Numerical Analysis},
publisher = {Elsevier},
volume = {10},
pages = {571-612},
year = {2003},
booktitle = {Special Volume, Computational Chemistry},
issn = {1570-8659},
doi = {10.1016/S1570-8659(03)10009-9},
author = {Jean-Luc Fattebert and Marco Buongiorno Nardelli}
}

@inproceedings{Fattebert2001,
  title={Linear multigrid techniques in self-consistent electronic structure calculations},
  author={Jean-Luc Fattebert},
  pages={104-111},
  booktitle={Multiscale Computational Methods in Chemistry and Physics},
  editor={Brandt, A. and Bernholc, J. and Binder, K.},
  isbn={9781586031411},
  lccn={00109988},
  series={NATO Science Series},
  year={2001},
  publisher={IOS Press}
}

@article{krack2005,
    author = {Krack, M.},
    title = {Pseudopotentials for {H} to {Kr} optimized for gradient-corrected exchange-correlation functionals},
    journal = {Theor Chem Acc},
    year = {2005},
    doi = {10.1007/s00214-005-0655-y}
}

@article{Goedecker1996,
  title = {Separable dual-space {Gaussian} pseudopotentials},
  author = {Goedecker, S. and Teter, M. and Hutter, J.},
  journal = {Phys. Rev. B},
  volume = {54},
  issue = {3},
  pages = {1703--1710},
  year = {1996},
  publisher = {American Physical Society},
  doi = {10.1103/PhysRevB.54.1703}
}

@article{Higham_Mary_2022, 
title={Mixed precision algorithms in numerical linear algebra},
volume={31},
DOI={10.1017/S0962492922000022},
journal={Acta Numerica},
author={Higham, Nicholas J. and Mary, Theo},
year={2022},
pages={347–414}
}

@article{aliaga2022,
  title={Compressed basis {GMRES} on high-performance graphics processing units},
  author={José I Aliaga and Hartwig Anzt and Thomas Grützmacher and Enrique S Quintana-Orti and Andrés E Tomás},
  journal={The International Journal of High Performance Computing Applications},
  volume = 37, 
  Issue = 2,
  year=2022,
  doi={10.1177/1094342022111514}
}

@article{Yamazaki2015,
author = {Yamazaki, Ichitaro and Tomov, Stanimire and Dongarra, Jack},
title = {Mixed-Precision {Cholesky QR} Factorization and Its Case Studies on Multicore {CPU} with Multiple {GPUs}},
journal = {SIAM Journal on Scientific Computing},
volume = {37},
number = {3},
pages = {C307-C330},
year = {2015},
doi = {10.1137/14M0973773}
}

@InProceedings{Yamazaki2015b,
author="Yamazaki, Ichitaro and Tomov, Stanimire and Dong, Tingxing and Dongarra, Jack",
editor="Dayd{\'e}, Michel and Marques, Osni and Nakajima, Kengo",
title="Mixed-Precision Orthogonalization Scheme and Adaptive Step Size for Improving the Stability and Performance of {CA-GMRES} on {GPUs}",
booktitle="High Performance Computing for Computational Science -- VECPAR 2014",
year="2015",
publisher="Springer International Publishing",
address="Cham",
pages="17--30",
isbn="978-3-319-17353-5"
}

@article{ovtchinnikov2006ii,
  title={Cluster robust error estimates for the Rayleigh--Ritz approximation II: Estimates for eigenvalues},
  author={Ovtchinnikov, Evgueni},
  journal={Linear algebra and its applications},
  volume={415},
  number={1},
  pages={188--209},
  year={2006},
  publisher={Elsevier}
}

@article{HETMANIUK2006,
title = {Basis selection in {LOBPCG}},
journal = {Journal of Computational Physics},
volume = {218},
number = {1},
pages = {324-332},
year = {2006},
issn = {0021-9991},
doi = {10.1016/j.jcp.2006.02.007},
author = {U. Hetmaniuk and R. Lehoucq}
}

@article{MARIS2022,
title = {Accelerating an iterative eigensolver for nuclear structure configuration interaction calculations on {GPUs} using {OpenACC}},
journal = {Journal of Computational Science},
volume = {59},
pages = {101554},
year = {2022},
issn = {1877-7503},
doi = {10.1016/j.jocs.2021.101554},
author = {Pieter Maris and Chao Yang and Dossay Oryspayev and Brandon Cook}
}

@article{Duersch2018,
author = {Duersch, Jed A. and Shao, Meiyue and Yang, Chao and Gu, Ming},
title = {A Robust and Efficient Implementation of {LOBPCG}},
journal = {SIAM Journal on Scientific Computing},
volume = {40},
number = {5},
pages = {C655-C676},
year = {2018},
doi = {10.1137/17M1129830}
}

@article{BOTTIN2008,
title = {Large-scale ab initio calculations based on three levels of parallelization},
journal = {Computational Materials Science},
volume = {42},
number = {2},
pages = {329-336},
year = {2008},
issn = {0927-0256},
doi = {10.1016/j.commatsci.2007.07.019},
author = {François Bottin and Stéphane Leroux and Andrew Knyazev and Gilles Zérah}
}

@book{higham2002accuracy,
  title     = {Accuracy and Stability of Numerical Algorithms},
  author    = {Higham, Nicholas J.},
  edition   = {2nd},
  year      = {2002},
  publisher = {Society for Industrial and Applied Mathematics},
  address   = {Philadelphia, PA, USA},
  isbn      = {978-0-89871-521-0},
  doi       = {10.1137/1.9780898718027}
}

@article{Xu2026,
author = {Xu, Tianshi and Zhang, Zechen and Chen, Jie and Saad, Yousef and Xi, Yuanzhe},
title = {Mixed-Precision Orthogonalization-Free Projection Methods for Eigenvalue and Singular Value Problems},
journal = {SIAM Journal on Scientific Computing},
volume = {48},
number = {3},
pages = {B544-B568},
year = {2026},
doi = {10.1137/25M1756922}
}

@article{Mathias1998,
author = {Mathias, Roy},
title = {Quadratic Residual Bounds for the Hermitian Eigenvalue Problem},
journal = {SIAM Journal on Matrix Analysis and Applications},
volume = {19},
number = {2},
pages = {541-550},
year = {1998},
doi = {10.1137/S0895479896310536}
}

@article{Abdelfattah2021,
author = {Ahmad Abdelfattah and Hartwig Anzt and Erik G Boman and Erin Carson and Terry Cojean and Jack Dongarra and Alyson Fox and Mark Gates and Nicholas J Higham and Xiaoye S Li and Jennifer Loe and Piotr Luszczek and Srikara Pranesh and Siva Rajamanickam and Tobias Ribizel and Barry F Smith and Kasia Swirydowicz and Stephen Thomas and Stanimire Tomov and Yaohung M Tsai and Ulrike Meier Yang},
title ={A survey of numerical linear algebra methods utilizing mixed-precision arithmetic},
journal = {The International Journal of High Performance Computing Applications},
volume = {35},
number = {4},
pages = {344-369},
year = {2021},
doi = {10.1177/10943420211003313}
}

@article{Kashi2026,
  author    = {Aditya Kashi and Hao Lu and Wesley Brewer and David Rogers and Michael Matheson and Mallikarjun Shankar and Feiyi Wang},
  title     = {Mixed-precision numerics in scientific applications: survey and perspectives},
  journal   = {The Journal of Supercomputing},
  year      = {2026},
  volume    = {82},
  number    = {5},
  pages     = {287},
  doi       = {10.1007/s11227-026-08264-4},
  issn      = {1573-0484}
}

@article{Higham2019,
author = {Higham, Nicholas J. and Mary, Theo},
title = {A New Approach to Probabilistic Rounding Error Analysis},
journal = {SIAM Journal on Scientific Computing},
volume = {41},
number = {5},
pages = {A2815-A2835},
year = {2019},
doi = {10.1137/18M1226312}
}

@article{Saad2010,
author = {Saad, Yousef and Chelikowsky, James R. and Shontz, Suzanne M.},
title = {Numerical Methods for Electronic Structure Calculations of Materials},
journal = {SIAM Review},
volume = {52},
number = {1},
pages = {3-54},
year = {2010},
doi = {10.1137/060651653}
}

@article{Hu2016,
title = {Theoretical studies of the global minima and polarizabilities of small lithium clusters},
journal = {Chemical Physics Letters},
volume = {644},
pages = {235-242},
year = {2016},
doi = {10.1016/j.cplett.2015.11.049},
author = {Han-Shi Hu and Ya-Fan Zhao and Jeff R. Hammond and Eric J. Bylaska and Edoardo Aprà and Hubertus J.J. {van Dam} and Jun Li and Niranjan Govind and Karol Kowalski},
}

@article{Manna2023,
author={Manna, Sukriti and Wang, Yunzhe and Hernandez, Alberto
and Lile, Peter
and Liu, Shanping
and Mueller, Tim},
year=2023,
title={A database of low-energy atomically precise nanoclusters},
journal={Scientific Data},
page={308},
volume=10,
doi={10.1038/s41597-023-02200-4}
}

@misc{carson2026,
      title={Mixed precision thin {SVD} algorithms based on the {Gram} matrix}, 
      author={Erin Carson and Yuxin Ma and Meiyue Shao},
      year={2026},
      archivePrefix={arXiv},
      primaryClass={math.NA},
      url={https://arxiv.org/abs/2603.11953}, 
}

@article{Carson2018,
author = {Carson, Erin and Higham, Nicholas J.},
title = {Accelerating the Solution of Linear Systems by Iterative Refinement in Three Precisions},
journal = {SIAM Journal on Scientific Computing},
volume = {40},
number = {2},
pages = {A817-A847},
year = {2018},
doi = {10.1137/17M1140819},
}

@article{kokkos2022,
	title = {Kokkos 3: programming model extensions for the exascale era},
	volume = {33},
	issn = {1558-2183},
	doi = {10.1109/TPDS.2021.3097283},
	number = {4},
	journal = {IEEE Transactions on Parallel and Distributed Systems},
	author = {Trott, Christian R. and Lebrun-Grandié, Damien and Arndt, Daniel and Ciesko, Jan and Dang, Vinh and Ellingwood, Nathan and Gayatri, Rahulkumar and Harvey, Evan and Hollman, Daisy S. and Ibanez, Dan and Liber, Nevin and Madsen, Jonathan and Miles, Jeff and Poliakoff, David and Powell, Amy and Rajamanickam, Sivasankaran and Simberg, Mikael and Sunderland, Dan and Turcksin, Bruno and Wilke, Jeremiah},
	month = apr,
	year = {2022},
	note = {Conference Name: IEEE Transactions on Parallel and Distributed Systems},
	pages = {805--817},
}

@article{nottoli2023,
author={T. Nottoli and I Giannì and A. Levitt and F. Lipparini},
title={A robust, open-source implementation of the locally optimal block preconditioned conjugate gradient for large eigenvalue problems in quantum chemistry},
journal={Theoretical Chemistry Accounts},
volume={142},
number={69},
year={2023},
doi={10.1007/s00214-023-03010-y}
}

@article{PBE,
  title = {Generalized Gradient Approximation Made Simple},
  author = {Perdew, John P. and Burke, Kieron and Ernzerhof, Matthias},
  journal = {Phys. Rev. Lett.},
  volume = {77},
  issue = {18},
  pages = {3865--3868},
  year = {1996},
  publisher = {American Physical Society},
  doi = {10.1103/PhysRevLett.77.3865}
}

@misc{MGmol,
  author       = { },
  title        = {{MGmol: Real-space (Finite Difference) First-Principles Molecular Dynamics code}},
  howpublished = {\url{https://github.com/LLNL/mgmol}},
  year         = {2026}
}

@misc{ExCL,
  author       = { },
  title        = {{ORNL Exascale Computing Laboratory (ExCL)}},
  howpublished = {\url{https://www.excl.ornl.gov/}},
  year         = {2026}
}

\end{document}